\ifdefined\pdfoutput\pdfoutput=1\fi 
\documentclass[11pt,a4paper]{article}

\usepackage{iftex}
\ifPDFTeX
  \usepackage[T1]{fontenc}
  \usepackage[utf8]{inputenc}
  \usepackage{lmodern}
\fi
\usepackage[american]{babel}
\usepackage[a4paper,margin=2.4cm]{geometry}
\usepackage{parskip}
\usepackage{amsmath,amsthm}
\ifPDFTeX
  \usepackage{amssymb}
\else
  \usepackage{unicode-math}
\fi

\usepackage{xcolor}
\usepackage{enumitem,needspace}
\usepackage[autostyle]{csquotes}
\usepackage{tikz}
\usetikzlibrary{arrows.meta,calc}
\usepackage[most]{tcolorbox}
\usepackage[hidelinks,pdftitle={Fair balancing of numbers under the doubling rule},pdfauthor={Torben Schürenberg, Tom Freudenberg},pdflang={en-US}]{hyperref}
\usepackage[capitalise,noabbrev]{cleveref}

\definecolor{akzent}{RGB}{40,70,120}     
\definecolor{invcol}{RGB}{176,84,0}      
\definecolor{algcol}{RGB}{58,70,90}      
\definecolor{movecol}{RGB}{200,60,45}    

\theoremstyle{plain}
\newtheorem{theorem}{Theorem}[section]
\newtheorem{lemma}[theorem]{Lemma}
\newtheorem{proposition}[theorem]{Proposition}
\newtheorem{corollary}[theorem]{Corollary}

\newtheorem{mainthm}{Theorem}

\theoremstyle{definition}
\newtheorem{definition}[theorem]{Definition}

\theoremstyle{remark}

\crefname{mainthm}{Theorem}{Theorems}
\crefname{theorem}{Theorem}{Theorems}
\crefname{lemma}{Lemma}{Lemmas}
\crefname{proposition}{Proposition}{Propositions}
\crefname{corollary}{Corollary}{Corollaries}
\crefname{conjecture}{Conjecture}{Conjectures}
\crefname{definition}{Definition}{Definitions}
\crefname{example}{Example}{Examples}
\crefname{remark}{Remark}{Remarks}
\crefname{section}{Section}{Sections}
\crefname{subsection}{Section}{Sections}
\crefname{figure}{Figure}{Figures}
\crefname{table}{Table}{Tables}

\theoremstyle{plain}
\newtheorem{invariant}{Invariant}        
\crefname{invariant}{Invariant}{Invariants}
\Crefname{invariant}{Invariant}{Invariants}

\tcbset{result/.style={enhanced, colback=akzent!4, colframe=akzent, boxrule=0.7pt, arc=2pt,
    left=6pt, right=6pt, top=2pt, bottom=4pt, before skip=8pt, after skip=8pt}}

\newtcbtheorem[crefname={Algorithm}{Algorithms}]{algo}{Algorithm}{
  enhanced, breakable, colback=white, colframe=algcol, boxrule=0.8pt, arc=2pt,
  fonttitle=\bfseries, coltitle=white, colbacktitle=algcol,
  separator sign none, description delimiters parenthesis,
  left=7pt, right=7pt, top=5pt, bottom=5pt, before skip=10pt, after skip=8pt}{alg}

\setlist{itemsep=2pt,topsep=3pt}
\newlist{steps}{description}{1}
\setlist[steps]{font=\bfseries\color{algcol}, leftmargin=0pt, itemsep=6pt, topsep=5pt}
\newlist{algcases}{description}{1}
\setlist[algcases]{font=\itshape, leftmargin=1.2em, itemsep=2pt, topsep=3pt}

\newcommand{\F}[1]{F_{#1}}
\newcommand{\Ione}{\textup{(I1)}}
\newcommand{\Itwo}{\textup{(I2)}}
\newcommand{\Cone}{\textup{(C1)}}
\newcommand{\Ctwo}{\textup{(C2)}}
\newcommand{\bin}[1]{(#1)_2}
\newcommand{\qodd}{q_{\mathrm{odd}}}
\newcommand{\qeven}{q_{\mathrm{even}}}
\newcommand{\odd}{\operatorname{odd}}   
\newcommand{\kodd}{k_{\mathrm{odd}}}    
\newcommand{\keven}{k_{\mathrm{even}}}  

\tikzset{boardfill/.style={fill=akzent!6}, boardline/.style={draw=akzent, line width=0.8pt},
         token/.style={fill=akzent!85!black}}

\begin{document}

\begin{center}
  {\LARGE\bfseries Fair balancing of numbers under the doubling rule}\par\bigskip
  {\large Torben Schürenberg \qquad Tom Freudenberg}\par\smallskip
  {\small University of Bremen}
\end{center}

\begin{abstract}
\noindent
In a game from the early-years program of \emph{Mathe~2000}, $N$ tokens are distributed over $k$
fields, with at least one token on every field. A move takes from one field as many tokens as another
field holds and puts them onto that field, so the receiving field doubles its count. The goal is to reach a fair distribution, in which any two fields differ by at most one token. If $k$ divides $N$, this is the equal distribution with $N/k$ tokens on each field.
With 12 tokens on three fields, some initial distributions cannot be made fair,
whereas with 16 tokens on four fields all of them can. We ask which initial
distributions can be made fair, and for which pairs $(N,k)$ every initial distribution can.
\par\smallskip\noindent
We answer both questions completely. Two facts carry the whole analysis: the odd part of the greatest
common divisor of the counts never changes, and the number of fields with an odd count never increases.
For $k\ge3$, these are the only obstructions. Consequently, for such $k$, every initial distribution can be
made fair if and only if every odd prime factor $p$ of $N$ satisfies $pk>N$, and $N$ is smaller than $2k$ or
differs by at most one from a multiple of $2k$. All proofs are constructive, and we provide explicit
algorithms that reach a fair distribution whenever this is possible. 
\end{abstract}

\section{Introduction}\label{sec:intro}

\subsection{A game from the classroom}

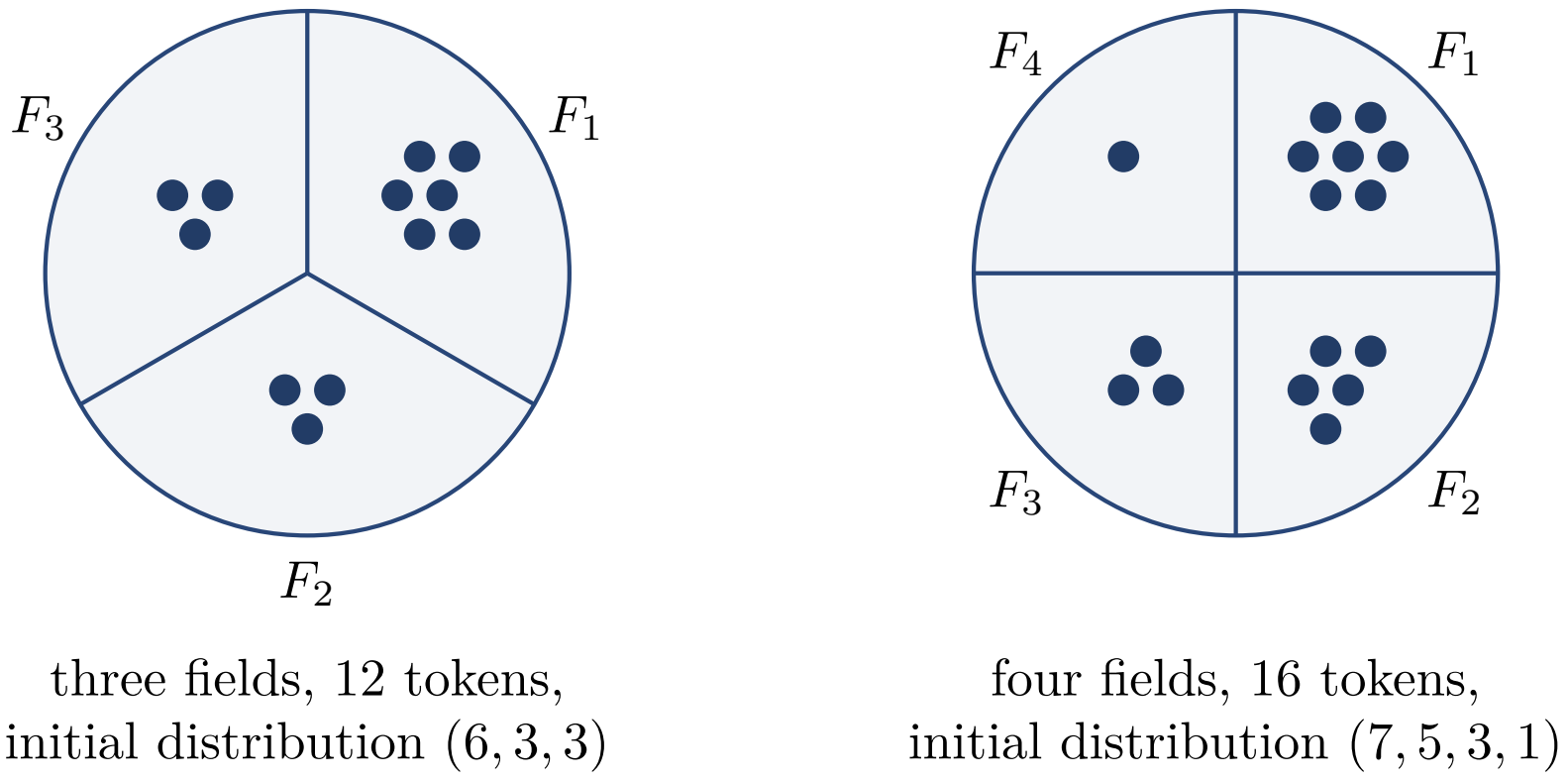
\begin{figure}[htbp]
\centering
\begin{tikzpicture}
\begin{scope}[xshift=0cm]
  \fill[boardfill] (0,0) circle (1.75);
  \draw[boardline] (0,0) -- (90.0:1.75);
  \draw[boardline] (0,0) -- (-30.0:1.75);
  \draw[boardline] (0,0) -- (-150.0:1.75);
  \draw[boardline] (0,0) circle (1.75);
  \fill[token] (0.900,0.520) circle (0.105);
  \fill[token] (0.750,0.260) circle (0.105);
  \fill[token] (0.600,0.520) circle (0.105);
  \fill[token] (1.050,0.260) circle (0.105);
  \fill[token] (0.750,0.779) circle (0.105);
  \fill[token] (1.050,0.779) circle (0.105);
  \node[font=\small] at (1.793,1.035) {$F_{1}$};
  \fill[token] (0.000,-1.039) circle (0.105);
  \fill[token] (0.150,-0.779) circle (0.105);
  \fill[token] (-0.150,-0.779) circle (0.105);
  \node[font=\small] at (0.000,-2.070) {$F_{2}$};
  \fill[token] (-0.900,0.520) circle (0.105);
  \fill[token] (-0.600,0.520) circle (0.105);
  \fill[token] (-0.750,0.260) circle (0.105);
  \node[font=\small] at (-1.793,1.035) {$F_{3}$};
  \node[font=\small, align=center] at (0,-2.95) {three fields, 12 tokens,\\ initial distribution $(6,3,3)$};
\end{scope}
\begin{scope}[xshift=6.2cm]
  \fill[boardfill] (0,0) circle (1.75);
  \draw[boardline] (0,0) -- (90.0:1.75);
  \draw[boardline] (0,0) -- (0.0:1.75);
  \draw[boardline] (0,0) -- (-90.0:1.75);
  \draw[boardline] (0,0) -- (-180.0:1.75);
  \draw[boardline] (0,0) circle (1.75);
  \fill[token] (0.750,0.779) circle (0.105);
  \fill[token] (0.600,0.520) circle (0.105);
  \fill[token] (0.450,0.779) circle (0.105);
  \fill[token] (0.900,0.520) circle (0.105);
  \fill[token] (0.600,1.039) circle (0.105);
  \fill[token] (1.050,0.779) circle (0.105);
  \fill[token] (0.900,1.039) circle (0.105);
  \node[font=\small] at (1.464,1.464) {$F_{1}$};
  \fill[token] (0.750,-0.779) circle (0.105);
  \fill[token] (0.600,-0.520) circle (0.105);
  \fill[token] (0.450,-0.779) circle (0.105);
  \fill[token] (0.900,-0.520) circle (0.105);
  \fill[token] (0.600,-1.039) circle (0.105);
  \node[font=\small] at (1.464,-1.464) {$F_{2}$};
  \fill[token] (-0.750,-0.779) circle (0.105);
  \fill[token] (-0.600,-0.520) circle (0.105);
  \fill[token] (-0.450,-0.779) circle (0.105);
  \node[font=\small] at (-1.464,-1.464) {$F_{3}$};
  \fill[token] (-0.750,0.779) circle (0.105);
  \node[font=\small] at (-1.464,1.464) {$F_{4}$};
  \node[font=\small, align=center] at (0,-2.95) {four fields, 16 tokens,\\ initial distribution $(7,5,3,1)$};
\end{scope}
\end{tikzpicture}
\caption{The two boards of the game \emph{Balancing the Numbers}.}
\label{fig:boards}
\end{figure}

The early-years program of the project \emph{Mathe~2000}\footnote{\emph{Mathe~2000} is a project on
mathematics education at TU Dortmund, founded by E.\,Ch.~Wittmann and G.\,N.~Müller. Its
early-years materials accompany the textbook series \emph{Das Zahlenbuch}.} uses logical
games to develop children's concept of numbers. One of them is the game \emph{Ausgleich der Zahlen}
(translated as \emph{Balancing the Numbers}), which is played on two boards. The first board is a circle divided into
three sectors, the \emph{fields} (\cref{fig:boards}, left). The game is played with 12 tokens
according to the following rules. First, the tokens are placed on the three fields so that every
field holds at least one token. Then, in each move, one may take from one field as many tokens as
already lie on another field and put them onto that field. The aim is to reach the \emph{equal
distribution}, with the same number of tokens, namely four, on every field. The second board is
a circle divided into four sectors (\cref{fig:boards}, right), on which 16 tokens are played
according to the same rules.

For example, starting from $(2,3,7)$, the third field gives three tokens to the second, and then the
second gives two tokens to the first:
\[
  (2,3,7)\longrightarrow(2,6,4)\longrightarrow(4,4,4).
\]
Playing the game, one soon notices a difference between the two boards. On the first board there is
an initial distribution from which the equal distribution can never be reached, namely $(6,3,3)$:
the only moves that do not empty a field take three tokens from the field with six onto a field with
three, and they merely produce $(3,6,3)$ or $(3,3,6)$, the same counts in a different order. On the
second board, in contrast, every initial distribution leads to the equal distribution. Experimenting
with other numbers of tokens, one finds $(6,6,3)$ on three fields with 15 tokens: as for $(6,3,3)$,
every move either empties a field or merely reorders the counts. One might suspect that 20 tokens on
five fields also allow such an initial distribution. However, this is not the case.
If $k$ does not divide $N$, it is not possible to reach an equal distribution. In this case we aim for distributing the tokens as evenly as possible, i.e., reaching a fair distribution in which any two fields differ by at most one token.

The aim of this paper is to analyze the structure of such games and to answer the question:
\emph{exactly when does every initial distribution lead to the fair distribution?} Along the way we
decide for every single initial distribution whether it can be made fair.

\subsection{Rules and notation}\label{sec:game}

Let $k\ge1$ and $N$ be integers. There are $k$ fields $\F1,\dots,\F k$ and $N$ tokens. A
\emph{state} (or \emph{distribution}) is a tuple $d=(d_1,\dots,d_k)$ of non-negative integers with
$d_1+\dots+d_k=N$. The number $d_i$ of tokens on $\F i$ is the \emph{count} of $\F i$. An \emph{initial distribution} is a state in which every count is positive, that is, every field holds at least one token. Initial distributions
exist if and only if $N\ge k$, and we assume this throughout.

\begin{definition}[Doubling rule]\label{def:doubling}
A \emph{move} from $\F i$ to $\F j$ ($i\ne j$) takes from $\F i$ as many tokens as lie on $\F j$ and
puts them onto $\F j$. It is allowed if $d_i\ge d_j\ge1$, and it changes the two counts by
\[
  \{d_i,\;d_j \}\;\longmapsto\;\{d_i-d_j,\;2d_j\}.
\]
All other counts stay the same.
\end{definition}

Write $N=qk+r$ with integers $q\ge1$ and $0\le r<k$. A state is \emph{fair} if any two of its counts
differ by at most one. Since the counts add up to $N$, a fair state has exactly $r$ fields with $q+1$
tokens and $k-r$ fields with $q$ tokens. It is unique up to the order of the fields, and we denote it
by~$T$. If $k$ divides $N$, then $r=0$, and $T=(n,\dots,n)$ with $n=N/k$ is the \emph{equal
distribution}.

An initial distribution $d$ \emph{can be made fair} if a fair state
can be reached from $d$ by finitely many moves. Otherwise we call $d$ \emph{hopeless}. The pair
$(N,k)$ is \emph{good} if every initial distribution can be made fair. The game asks whether $(12,3)$
and $(16,4)$ are good.

Two simple observations already give important insights into the game.
\begin{enumerate}[label=\textup{(\arabic*)},ref=\textup{(\arabic*)},leftmargin=*]
  \item\label{obs:dead} \emph{Empty fields are dead.} An empty field can never receive tokens (it
        would receive none) and can never give any. Once a field is empty, it stays empty, and the
        fair state, which has tokens on every field, is out of reach. A move empties a field exactly if the
        two counts are equal. We therefore never make such a move: from now on, every move is between
        two fields with different counts, and no field is ever emptied.
  \item\label{obs:smaller} \emph{The smaller field doubles.} If two fields hold $x<y$ tokens, the
        move between them must go from the larger to the smaller field:
        \[
          \{x,\;y\}\;\longmapsto\;\{2x,\;y-x\}.
        \]
        So a move is determined by the choice of two fields with different counts: \emph{the smaller
        count doubles, and the larger count pays for it.}
\end{enumerate}

We write $\gcd(d)=\gcd(d_1,\dots,d_k)$ for the greatest common divisor of the counts. For a positive integer $x$, its \emph{odd part} $\odd(x)$ is the largest odd divisor of $x$.
Thus $x=\odd(x)\cdot2^e$ with $e\ge0$. For example, $\odd(12)=3$, and $x$ is a power of $2$ if and only if
$\odd(x)=1$. To save parentheses, we write $\odd(\gcd d)$ for $\odd(\gcd(d))$.

A field is \emph{odd} or \emph{even} according to its count, and $\kodd(d)$ and $\keven(d)=k-\kodd(d)$
denote the numbers of odd and even fields of $d$. Since the counts add up to $N$, we always have $\kodd(d)\equiv N\pmod 2$.

For the fair state $T$ these quantities are easy to read off. If $k\mid N$, then $\gcd(T)=n$. Otherwise
both $q$ and $q+1$ occur in $T$, so $\gcd(T)=1$. To count the odd fields of $T$, write $N=2kj+\rho$
with $0\le\rho<2k$. If $\rho<k$, then $q=2j$ is even and $r=\rho$, so the odd fields of $T$ are the
$r$ fields with $q+1$ tokens, and $\kodd(T)=\rho$. If $\rho\ge k$, then $q=2j+1$ is odd and
$r=\rho-k$, so the odd fields are the $k-r$ fields with $q$ tokens, and $\kodd(T)=2k-\rho$. In both
cases
\[
  \kodd(T)\ \text{is the distance from $N$ to the nearest multiple of $2k$.}
\]
\subsection{Main results}\label{sec:results}

The analysis rests on two invariants: the odd part $\odd(\gcd d)$ of the greatest
common divisor of the counts never changes, and the number $\kodd(d)$ of odd fields never increases.
Hence an initial distribution $d$ can only be made fair if
\[
  \Ione\quad \odd(\gcd T)=\odd(\gcd d)\qquad\text{and}\qquad\Itwo\quad\kodd(T)\le\kodd(d).
\]
Our main result, \cref{thm:2}, says that, apart from the case of two fields, nothing else can go wrong: for $k\ge3$,
an initial distribution can be made fair if and only if it satisfies \Ione\ and \Itwo. \cref{thm:3} translates this into conditions on $N$ and $k$: for $k\ge3$, the pair $(N,k)$ is good if and only if
\[
  \begin{aligned}
    &\Cone\quad\text{every odd prime factor $p$ of $N$ satisfies $pk>N$, and}\\
    &\Ctwo\quad N<2k\quad\text{or}\quad N\equiv0,\ 1\ \text{or}\ {-1}\pmod{2k}.
  \end{aligned}
\]
Each condition is the shadow of one invariant: \Cone\ fails exactly if some initial distribution
violates \Ione, and \Ctwo\ fails exactly if some initial distribution violates \Itwo. 
For three
fields, $(N,3)$ is good if and only if $N$ is a prime or $N\in\{4,6\}$ (\cref{cor:small}).

For the equal distribution, \cref{thm:1} gives the answer for every $k$: an initial distribution $d$
of $N=nk$ tokens can be made fair if and only if $\odd(n)=\odd(\gcd d)$, and $(nk,k)$ is good if and only
if $k=1$, or $n$ is a power of $2$ and every odd prime factor of $k$ is greater than $n$. So $(12,3)$
is not good, whereas $(16,4)$ and $(20,5)$ are. For two fields ($k=2$) and odd $N$, the question turns into
one about primitive roots: $(N,2)$ is good if and only if $N$ is a prime, and $2$ or $-2$ is a
primitive root modulo $N$ (\cref{prop:two}). Together with Hooley's work and the recent proof of the
extended Riemann hypothesis, this gives infinitely many good pairs $(N,2)$ (\cref{cor:twoinfinite}).

\subsection{How this paper is organized}

\Cref{sec:invariants} introduces the two invariants. \Cref{sec:equal} treats the equal distribution,
\cref{sec:general} arbitrary numbers of tokens for $k\ge3$, and \cref{sec:two} two fields. \Cref{sec:conclusion} closes with open problems. In
\cref{sec:equal,sec:general} the theorems come first. Their proofs refer to algorithms that follow
later in the same section, together with the reasons why they work. Every algorithm is introduced by
its \emph{core idea}, followed by its main steps in a box, by a proof of its correctness and by a bound on its number of moves.

\subsection{Related work}

The doubling move is old. In the \emph{double pouring problem}, posed at a 1971 olympiad in the
Soviet Union, three vessels contain integer amounts of water, and one may pour from one vessel into
another exactly as much as the latter already contains. The task is to show that some vessel can be
emptied (see~\cite{JL}). The same problem reappeared as Problem~C3 on the shortlist of the
International Mathematical Olympiad 1994~\cite{ISL}. Its classical solution reduces a count modulo a
smaller one and chooses the single transfers according to binary digits. Our binary absorption
(\cref{lem:absorb}) and the field with one token (\cref{lem:onetoken}) build on this idea. Chang and
Sederberg~\cite{CS} show that $N$ pennies in several boxes can always be gathered into at most two
boxes with the same kind of move, and into a single box if $N$ is a power of~$2$. In their argument
for powers of $2$, pennies are glued into pairs, which is also the idea behind our halving algorithm
(\cref{sec:equal}). Frei, Rossmanith and Wehner~\cite{FRW} asked how many pourings are needed to
empty a vessel, and Jäger and Lehtilä~\cite{JL} studied $k$ vessels. For two vessels they show that
$(x,y)$ can be emptied if and only if $(x+y)/\gcd(x,y)$ is a power of~$2$. Since a vessel can only be
emptied from two equal amounts, this is essentially the case $k=2$ of \cref{thm:1}(a).

All these works aim at concentrating the tokens, that is, at emptying fields. Our game has the
opposite aim: emptying a field is the one thing to avoid, and the goal is balance. A two-player
version of our game on three fields, in which the player who reaches the equal distribution wins, is the
game \emph{Ausgleich der Felder} by Wittmann and Müller~\cite{WM}. It also appears as a puzzle of the month
on the education server of the German state of Saxony-Anhalt~\cite{LSA}, where versions with 15 and 30
tokens are suggested. By \cref{thm:1}, with 15 tokens an initial distribution can
only be made fair if it is fair from the start, and with 30 tokens only if all counts are multiples of
$5$. We are not aware of earlier work on the balancing question itself.

\section{Two invariants}\label{sec:invariants}

Before we look for good strategies, we ask what a move \emph{cannot} change. 
\begin{invariant}[Odd divisors do not change]\label{inv:odd}
Let $t$ be an odd number. Then $t$ divides all counts before a move if and only if $t$ divides all
counts after the move. In particular, the odd part $\odd(\gcd d)$ of the greatest common divisor never
changes.    
\end{invariant}

\begin{proof}
A move replaces $\{d_i,d_j\}$ by $\{d_i-d_j,\,2d_j\}$ and leaves the other counts alone. If $t$ divides
$d_i$ and $d_j$, it divides $d_i-d_j$ and $2d_j$. Conversely, if $t$ divides $d_i-d_j$ and $2d_j$,
then $t\mid d_j$ because $t$ is odd, and hence $t\mid d_i=(d_i-d_j)+d_j$. So the odd common divisors
of all counts are the same before and after the move. The largest of them is $\odd(\gcd d)$.
\end{proof}

Factors $2$, in contrast, can change: along $(2,3,7)\to(2,6,4)\to(4,4,4)$ the greatest common
divisor grows from $1$ to $4$. This difference is the key to \cref{sec:equal}.

\begin{invariant}[Number of odd fields never increases]\label{inv:parity}
The number $\kodd$ of odd fields never increases. More precisely, a move between two odd fields
decreases $\kodd$ by $2$, and every other move leaves $\kodd$ unchanged.
\end{invariant}

\begin{proof}
After the move, $2d_j$ is even, and $d_i-d_j$ is odd if and only if exactly one of $d_i$ and $d_j$ is odd.
So two odd fields become two even fields, an odd and an even field become an odd and an even field
again, and two even fields stay even.
\end{proof}

\needspace{8\baselineskip}
Together, the two invariants mark two kinds of hopeless initial distributions.

\begin{corollary}[Two necessary conditions]\label{cor:obstructions}
If a state $d'$ can be reached from a state $d$, then $\odd(\gcd d')=\odd(\gcd d)$ and
$\kodd(d')\le\kodd(d)$. In particular, an initial distribution $d$ can be made fair only if
\[
  \Ione\quad \odd(\gcd T)=\odd(\gcd d)\qquad\text{and}\qquad\Itwo\quad\kodd(T)\le\kodd(d).
\]
\end{corollary}

\begin{proof}
By \cref{inv:odd}, no move changes the odd part of the greatest common divisor, and by
\cref{inv:parity}, no move increases the number of odd fields. Applying this to every move on the
way from $d$ to $d'$ gives the first statement, and the case $d'=T$ gives the second.
\end{proof}

To decide whether a pair $(N,k)$ is good, we observe the following.

\begin{lemma}\label{lem:values}
Let $k\ge2$ and $N\ge k$. A positive integer $g$ is the greatest common divisor of some initial distribution if and only if $g\mid N$ and $gk\le N$. In this case $(g,\dots,g,\,N-(k-1)g)$ is such an initial distribution.
\end{lemma}

\begin{proof}If $g=\gcd(d)$, then $g$ divides the sum $\sum d_i = N$, and every count is a positive
multiple of $g$, so $gk\leq N$. Conversely, if $g\mid N$ and $gk\le N$, then the last count
$N-(k-1)g$ is a multiple of $g$ and at least $g$, and the greatest common divisor is
$\gcd(g,\,N-(k-1)g)=\gcd(g,N)=g$.
\end{proof}

\section{Warm-up: the equal distribution}\label{sec:equal}

In this section we start with the case $N=nk$, and the goal is the equal distribution $(n,\dots,n)$. 
For even $n$ we have $\kodd(T)=0$, so $\kodd(T)\le\kodd(d)$ for every initial distribution $d$. 
For odd $n$, the only initial distribution that can be made fair is $T$ itself, since our move always doubles the count on one field. Hence, we can never reach the odd number $n$ on all fields simultaneously. 
Moreover, \Ione\ forces $d=T$ in this case, since $n=\odd(\gcd d)$ means that $n$ divides every count,
and the $k$ counts add up to $nk$.
Consequently, if \Ione\ holds, then so does \Itwo\ in this setup.

We first state and prove \cref{thm:1}. Its proof uses the \emph{halving algorithm},
which follows in \cref{sec:halving}.

\subsection{Which initial distributions can be made fair}

\begin{tcolorbox}[result]
\begin{mainthm}[Equal distribution]\label{thm:1}
Let $N=nk$.
\begin{enumerate}[label=\textup{(\alph*)}]
  \item An initial distribution $d$ can be made fair if and only if $\odd(n)=\odd(\gcd d)$.
  \item $(N,k)$ is good if and only if $k=1$, or $n$ is a power of $2$ and every odd prime factor of
        $k$ is greater than $n$.
\end{enumerate}
\end{mainthm}
\end{tcolorbox}

\begin{proof}
(a) If $d$ can be made fair, then $\odd(n)=\odd(\gcd T)=\odd(\gcd d)$ by \cref{cor:obstructions}. Conversely,
if $\odd(n)=\odd(\gcd d)$, then \cref{alg:halving} in \cref{sec:halving} makes $d$ fair.

(b) For $k=1$ the only initial distribution is $(n)$ itself. Let $k\ge2$. By part~(a) and
\cref{lem:values}, $(N,k)$ is good if and only if $\odd(n)=\odd(g)$ for every divisor $g$
of $nk$ with $g\le n$. For $g=1$ this condition says that $\odd(n)=1$, that is, $n$ is a power of $2$. For
such $n$ it says that no divisor $g\le n$ of $nk$ has an odd prime factor, that is, no odd prime
$p\le n$ divides $nk$. As $n$ is a power of $2$, this means that every odd prime factor of $k$ is
greater than $n$.
\end{proof}

\needspace{5\baselineskip}
\begin{corollary}\label{cor:equal}
Let $k\ge2$, and let $p$ be the smallest odd prime factor of $k$, with $p=\infty$ if $k$ is a power of
$2$. Then $(nk,k)$ is good if and only if $n$ is a power of $2$ smaller than $p$.
\end{corollary}

For the boards of the game, $(12,3)$ is not good, since the odd prime $3$ divides $k=3$ and is not
greater than $n=4$. Up to the order of the fields, $(3,3,6)$ is the only hopeless initial distribution,
because every other one satisfies $\odd(4)=1=\odd(\gcd d)$. The pairs $(16,4)$ and $(20,5)$ are good. With 15 tokens on three
fields, $n=5$ is odd, so by the beginning of this section only $(5,5,5)$ itself can be made fair.

\subsection{The halving algorithm}\label{sec:halving}

It remains to show how every initial distribution $d$ with $\odd(n)=\odd(\gcd d)$ can be made fair, as required in the proof
of \cref{thm:1}.

\begin{figure}[tbp]
\centering
\begin{tikzpicture}[x=1cm, y=1cm, >=Stealth,
  fieldbox/.style={draw=akzent, rounded corners=3pt, fill=akzent!5,
                   minimum width=1.5cm, minimum height=1.45cm},
  grp/.style={draw=akzent!80, rounded corners=2pt}]
  \node[font=\small] at (2.55, 1.45) {Step~0: three tokens form a bundle};
  \node[font=\small] at (9.95, 1.45) {Step~2: two bundles form a double bundle};
  \foreach \cx/\fno/\ntop/\nbot in {%
    0/1/9/3, 1.7/2/9/3, 3.4/3/18/6, 5.1/4/12/4, 7.4/1/6/3, 9.1/2/2/1, 10.8/3/6/3, 12.5/4/2/1} {
    \node[font=\small] at (\cx, 0.98) {$F_{\fno}$};
    \node[fieldbox] at (\cx, 0) {};
    \node[fieldbox] at (\cx, -2.9) {};
    \node[font=\footnotesize] at (\cx, -0.97) {$\ntop$};
    \draw[->, thick, akzent] (\cx, -1.22) -- (\cx, -2.02);
    \node[font=\footnotesize] at (\cx, -3.87) {$\nbot$};
  }
  \foreach \gx/\gy in {%
    -0.36/0.2, 0.36/0.2, 0/-0.2, 1.34/0.2, 2.06/0.2, 1.7/-0.2, 3.04/0.4, 3.76/0.4, 3.04/0, 3.76/0,
    3.04/-0.4, 3.76/-0.4, 4.74/0.2, 5.46/0.2, 4.74/-0.2, 5.46/-0.2} {
    \draw[grp] ([shift={(-0.31,-0.13)}]\gx,\gy) rectangle ([shift={(0.31,0.13)}]\gx,\gy);
    \foreach \dx in {-0.19,0,0.19} \fill[black] ([xshift=\dx cm]\gx,\gy) circle (0.065);
    \fill[akzent!70] ([yshift=-2.9cm]\gx,\gy) circle (0.11);
  }
  \foreach \gx/\gy in {%
    7.04/0.2, 7.76/0.2, 7.4/-0.2, 9.1/0, 10.44/0.2, 11.16/0.2, 10.8/-0.2, 12.5/0} {
    \draw[grp] ([shift={(-0.31,-0.16)}]\gx,\gy) rectangle ([shift={(0.31,0.16)}]\gx,\gy);
    \foreach \dx in {-0.15,0.15} \fill[akzent!70] ([xshift=\dx cm]\gx,\gy) circle (0.11);
    \fill[akzent!60!black] ([yshift=-2.9cm]\gx,\gy) circle (0.16);
  }
\end{tikzpicture}
\caption{Step~0 and Step~2 of \cref{alg:halving} for $k=4$ and $n=12=3\cdot2^2$, so $t=3$ and $e=2$.
Small dots are single tokens, medium dots are bundles of three tokens, and large dots are double
bundles of six tokens. Left: in Step~0 every three tokens (framed) form a bundle, so the initial
distribution $(9,9,18,12)$ becomes $(3,3,6,4)$, and the target is $4$. Right: after round~1 all counts
are even, and in Step~2 every two bundles (framed) form a double bundle, so $(6,2,6,2)$ becomes
$(3,1,3,1)$, and the target is $2$.}
\label{fig:halving}
\end{figure}
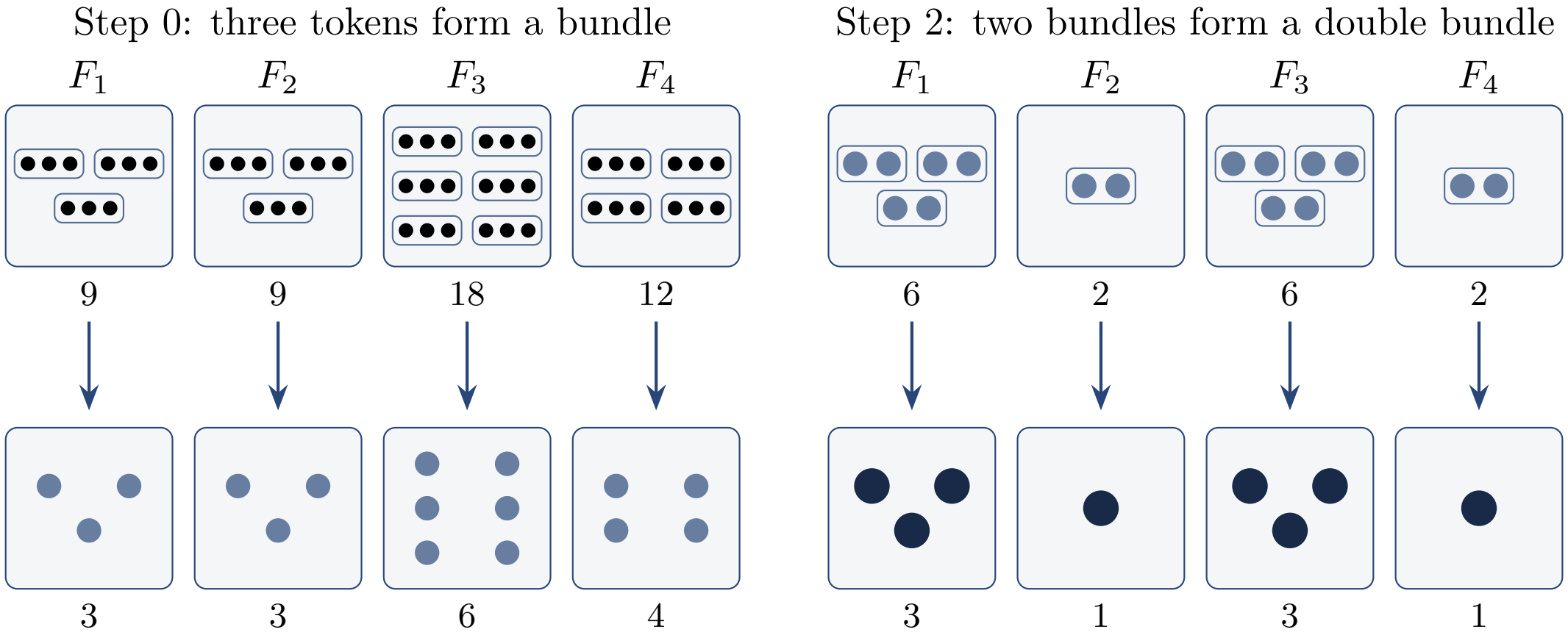

\paragraph{Core idea.}
\Cref{inv:odd} says that odd factors are fixed, but factors $2$ are not. So we divide out the
factors $2$ of the target one at a time. If all counts are even, we glue the tokens into pairs.
Counted in pairs, every count is halved, the target $n$ becomes $n/2$, and a move with pairs is just a
move with twice as many single tokens (\cref{fig:halving}). So it suffices to make all counts even.

Two odd fields with different counts $x<y$ become even in a single move, $\{x,y\}\mapsto\{2x,\,y-x\}$,
because the difference of two odd numbers is even. The only obstacle is that all odd fields might
hold the same number $x$. Then we first need an even field whose count is not $2x$, in order to
create a different odd count. That such a field exists is exactly what the condition
$\odd(n)=\odd(\gcd d)$ guarantees.

\begin{algo}{Halving}{halving}
\textbf{Input:} an initial distribution $d$ of $N=nk$ tokens with $\odd(n)=\odd(\gcd d)$. Write
$n=t\cdot2^e$ with $t=\odd(n)$.\\
\textbf{Output:} the equal distribution $(n,\dots,n)$, after at most $e\cdot k$ moves.
\begin{steps}
\item[Step 0 (bundle).] Bundle every $t$ tokens into one token (\cref{fig:halving}, left). Counted in bundles, the counts are
  $d_i/t$, their greatest common divisor has odd part $1$, and the target is $2^e$ on every field.
\item[Step 1 (make all counts even).] If the current target is $1$, go to the end. Otherwise, as long
  as there is an odd field:
  \begin{algcases}
    \item[Case A:] two odd fields hold different counts $x<y$. The larger pays the smaller:
      $\{x,y\}\mapsto\{2x,\,y-x\}$. Both fields are now even.
    \item[Case B:] all odd fields hold the same count $x$. Choose an even field whose count $z$ is
      different from $2x$, and make the move between it and a field with $x$. This creates an odd
      count different from $x$. Then continue with Case~A.
  \end{algcases}
\item[Step 2 (halve).] Now all counts are even. Glue the tokens into pairs (\cref{fig:halving}, right). From now on a pair counts
  as one token, so all counts and the target are halved. Steps~1 and~2 together form one \emph{round}.
  Go back to Step~1.
\item[End.] The target is $1$: there are $k$ positive counts with sum $k$, so every field holds
  exactly one token of the current size. Counted in single tokens, this is $(n,\dots,n)$.
\end{steps}
\end{algo}

\begin{proof}[Correctness of \cref{alg:halving}]
The doubling rule is homogeneous: if $\{d_i,d_j\}\mapsto\{d_i-d_j,\,2d_j\}$ is a move, then so is
$\{\lambda d_i,\lambda d_j\}\mapsto\{\lambda d_i-\lambda d_j,\,2\lambda d_j\}$ for every $\lambda\ge1$.
Hence every move with bundles or pairs is a move with single tokens, and we may count in tokens of the
current size throughout.

\emph{Step 0.} Here the condition on $d$ enters. Since $t=\odd(n)=\odd(\gcd d)$, the number $t$
divides every count, so the bundles are well defined. Counted in bundles, the greatest common divisor
is $\gcd(d)/t$, whose odd part is $1$, and the target is $n/t=2^e$.

\emph{Step 1.} Let $2^{e'}$ with $e'\ge1$ be the current target. The sum $2^{e'}k$ is even, so the number of
odd fields is even. In Case~A the move is allowed since $y>x$. Both new counts $2x$ and $y-x$ are
positive and even, and the number of odd fields drops by $2$.

In Case~B, suppose that every even count were equal to $2x$. Then only the counts $x$ and $2x$ would
occur, and the greatest common divisor would be $x$. Its odd part is still $1$: it was $1$ after
Step~0, it does not change under moves by \cref{inv:odd}, and it does not change under halving
either. As $x$ is odd, $x=1$. But then all counts would be $1$ or $2$, at least one of them $1$, and
the sum would be less than $2k\le2^{e'}k$, a contradiction. So there is an even count $z\ne2x$. In the
move between a field with $z$ and a field with $x$, the larger of the two pays and keeps the odd count
$|x-z|$, which differs from $x$ because $z\ne0$ and $z\ne2x$. Since the number of odd fields is even
and positive, another odd field still holds $x$, and Case~A applies to it and the new odd field.

So every two odd fields cost at most two moves, and Step~1 needs at most $k$ moves. No field is ever
emptied.

\emph{Step 2.} Halving all counts does not change the odd part of the greatest common divisor, and
the target becomes $2^{e'-1}$.

\emph{End.} After $e$ rounds the target is $1$, and the $k$ positive counts add up to $k$, so all of
them are~$1$.
\end{proof}

\paragraph{Number of moves.} Step~1 needs at most $k$ moves in each of the $e$ rounds, so
\cref{alg:halving} makes at most $k\cdot e\le k\log_2n$ moves.

This finishes the warm-up and provides a complete answer to the motivating examples with an equal goal distribution of $T=(n,\dots, n)$ and token number $N=nk$. 

\section{Arbitrary numbers of tokens for \texorpdfstring{$k\ge3$}{k >= 3}}\label{sec:general}

We now allow arbitrary $N$, so the fair state $T$ need not be the equal distribution.
For $k=2$, every move is predetermined (from the bigger field to the smaller one). Therefore, determining if $(N, 2)$ is good depends solely on number theory and will be tackled in \Cref{sec:two}. For $k\geq 3$ the choice of moves is important, and both invariants matter now. We show in \cref{thm:2} that
for $k\geq 3$ the conditions \Ione\ and \Itwo\ are also
sufficient, and we determine in \cref{thm:3} the good pairs $(N, k)$. If $k\mid N$, the proof
of \cref{thm:2} uses \cref{alg:halving}. For $k\nmid N$ it uses two new algorithms, which follow from
\cref{sec:plan} on.

\subsection{Characterizations}\label{sec:proofs}

\begin{tcolorbox}[result]
\begin{mainthm}[Main theorem]\label{thm:2}
Let $k\ge3$. An initial distribution $d$ can be made fair if and only if
\[
  \Ione\quad \odd(\gcd T)=\odd(\gcd d)\qquad\text{and}\qquad\Itwo\quad\kodd(T)\le\kodd(d).
\]
\end{mainthm}
\end{tcolorbox}

\begin{proof}
If $d$ can be made fair, then \Ione\ and \Itwo\ hold by \cref{cor:obstructions}. Conversely, let $d$
satisfy \Ione\ and \Itwo. If $k\mid N$, then \cref{alg:halving} in \cref{sec:halving} makes $d$ fair.
Let $k\nmid N$. Then $\gcd(T)=1$, so \Ione\ says that $\gcd(d)$ is a power of $2$. Since $T$ has an
odd field, \Itwo\ rules out that all counts of $d$ are even. Hence $\gcd(d)=1$. Such a $d$ is made fair
by \cref{alg:one} in \cref{sec:alg3} if $\kodd(T)=1$, and by \cref{alg:several} in \cref{sec:alg4} if
$2\le\kodd(T)$.
\end{proof}

Translated into conditions on $N$ and $k$, this gives the following result.
\begin{tcolorbox}[result]
\begin{mainthm}[Good pairs]\label{thm:3}
Let $k\ge2$.
\begin{enumerate}[label=\textup{(\alph*)}]
  \item Every initial distribution satisfies \Ione\ if and only if
        \[
          \Cone\quad\text{every odd prime factor $p$ of $N$ satisfies $pk>N$.}
        \]
  \item Every initial distribution satisfies \Itwo\ if and only if
        \[
          \Ctwo\quad N<2k\quad\text{or}\quad N\equiv0,\ 1\ \text{or}\ {-1}\pmod{2k}.
        \]
\end{enumerate}
Consequently, for $k\ge3$, the pair $(N,k)$ is good if and only if \Cone\ and \Ctwo\ hold. For $k=2$,
both conditions are still necessary. For odd $N$, however, they only say that $N$ is a prime, and this
is not sufficient (\cref{sec:two}).
\end{mainthm}
\end{tcolorbox}

\begin{proof}
\emph{(a) Condition \Cone\ and \Ione.} Suppose that \Cone\ fails, and let $p$ be an odd
prime with $p\mid N$ and $pk\le N$. By \cref{lem:values}, the initial distributions
$(1,\dots,1,\,N-k+1)$ and $(p,\dots,p,\,N-(k-1)p)$ have greatest common divisors $1$ and $p$. Their odd
parts $1$ and $p$ are different, so at least one of them differs from $\odd(\gcd T)$, and this initial
distribution violates \Ione.

Now suppose that \Cone\ holds, and let $d$ be an initial distribution. By
\cref{lem:values}, $g=\gcd(d)$ satisfies $g\mid N$ and $gk\le N$. So an odd prime
factor $p$ of $g$ would divide $N$ with $pk\le N$, which \Cone\ forbids. Hence $\odd(\gcd d)=1$ for every
initial distribution $d$, in particular for $T$, and \Ione\ holds.

\emph{(b) Condition \Ctwo\ and \Itwo.} Since $\kodd(T)$ is the distance from $N$ to the
nearest multiple of $2k$ (\cref{sec:game}),
\[
  \kodd(T)\le1\iff N\equiv0,\pm1\pmod{2k}.
\]
Suppose that \Ctwo\ fails. Then $2k\le N$ and $2\le\kodd(T)$. The initial distribution
$(2,\dots,2,\,N-2(k-1))$ has at most one odd field, so it
violates \Itwo.

Suppose that \Ctwo\ holds. If $N<2k$, then $N=k+r$, so $T$ consists of $r$ fields with $2$ tokens and $k-r$ fields with $1$ token, and $\kodd(T)=k-r$. In an initial distribution the excesses $d_i-1$ add up to $N-k=r$, so at most $r$ fields hold more than one token, and at least $k-r$ fields hold exactly one. Hence, every initial distribution satisfies \Itwo.
Otherwise $\kodd(T)\le1$, and since $\kodd(d)\equiv
N\equiv\kodd(T)\pmod 2$, every initial distribution satisfies $\kodd(T)\le\kodd(d)$.

\emph{Good pairs.} By \cref{cor:obstructions}, $(N,k)$ can only be good if every initial distribution
satisfies \Ione\ and \Itwo, that is, if \Cone\ and \Ctwo\ hold. For $k\ge3$, the converse holds by
\cref{thm:2}. For $k=2$ and odd $N$, condition \Ctwo\ always holds, since $N\equiv\pm1\pmod 4$, and
\Cone\ says that $N/p<2$ for every prime factor $p$ of $N$, that is, $N$ is a prime. Not every prime
gives a good pair: for $N=17$, the initial distribution $(3,14)$ cannot be made fair (\cref{sec:two}).
\end{proof}

\subsection{What the theorems say}

If $k\mid N$, condition \Cone\ implies \Ctwo: an odd prime factor $p$ of $n=N/k$ would satisfy
$pk\le N$, so $n$ is a power of $2$, and hence $N=k$ or $N\equiv0\pmod{2k}$. In this case
\cref{thm:3} reduces to \cref{thm:1}(b). If $k\nmid N$, both conditions matter. For a few fields they
read as follows.

\begin{corollary}\label{cor:small}
Recall that $N\ge k$.
\begin{enumerate}[label=\textup{(\alph*)}]
  \item $(N,3)$ is good if and only if $N$ is a prime or $N\in\{4,6\}$.
  \item $(N,4)$ is good if and only if $N\in\{5,6,9\}$, or $N\ge4$ is a power of $2$, or $N$ is a
        prime with $N\equiv\pm1\pmod 8$.
  \item $(N,5)$ is good if and only if $N\in\{5,6,7,8,9,10,20\}$, or $N$ is a prime with
        $N\equiv\pm1\pmod{10}$.
\end{enumerate}
\end{corollary}

\begin{table}[htbp]
\centering
\renewcommand{\arraystretch}{1.25}
\begin{tabular}{llll}
\hline
        & $k\le N<2k$ & even $N\ge2k$ & odd $N\ge2k$\\
\hline
$k=3$   & $3,4,5$     & $6$           & all primes\\
$k=4$   & $4,5,6,7$   & powers of $2$ & $9$ and the primes with $N\equiv\pm1\pmod 8$\\
$k=5$   & $5,\dots,9$ & $10$ and $20$ & the primes with $N\equiv\pm1\pmod{10}$\\
\hline
\end{tabular}
\caption{The numbers $N$ for which $(N,k)$ is good, sorted by size and parity.}
\label{tab:small}
\end{table}

\begin{proof}
We sort $N$ by size and parity. This gives the three cases below and the three columns of
\cref{tab:small}, and reading the table row by row gives (a), (b) and (c). Since $2k$ is even, an even
$N$ can satisfy \Ctwo\ only by $N\equiv0\pmod{2k}$, and an odd $N$ only by $N\equiv\pm1\pmod{2k}$.

\emph{Case 1: $k\le N<2k$.} Here \Ctwo\ holds, and so does \Cone, because every odd prime $p$
satisfies $pk\ge3k>N$. So every such $N$ is good.

\emph{Case 2: $N\ge2k$ is even.} Here \Ctwo\ says that $N=2kt$ for some $t\ge1$, and \Cone\ says
that every odd prime factor $p$ of $N$ satisfies $p>N/k=2t$.
\begin{itemize}[leftmargin=3.4em,labelwidth=2.6em,labelsep=0.5em,align=left,itemsep=2pt,parsep=0pt,topsep=3pt]
  \item[$k=3$:] The prime $3$ divides $N$, so $3>2t$. Hence $t=1$, and $N=6$ is good, since $3$ is its
        only odd prime factor.
  \item[$k=4$:] An odd prime factor of $N=8t$ would divide $t$ and thus be at most $t<2t$. So $N$ is a
        power of $2$, and conversely every power of $2$ from $8$ on is good.
  \item[$k=5$:] The prime $5$ divides $N$, so $5>2t$. Hence $t\in\{1,2\}$, and $N=10$ and $N=20$ are
        good, since $5$ is their only odd prime factor.
\end{itemize}

\enlargethispage{\baselineskip}
\emph{Case 3: $N\ge2k$ is odd.} Here \Ctwo\ says that $N\equiv\pm1\pmod{2k}$. A prime $N$ always
satisfies \Cone, since its only prime factor is $N$ itself and $Nk>N$. So a prime $N\ge2k$ is good if and only if
$N\equiv\pm1\pmod{2k}$. If $N$ is composite, let $p$ be its smallest prime factor. Then $N/p$ is odd
and at least $p\ge3$, and \Cone\ requires $N/p<k$.
\begin{itemize}[leftmargin=3.4em,labelwidth=2.6em,labelsep=0.5em,align=left,itemsep=2pt,parsep=0pt,topsep=3pt]
  \item[$k=3$:] No composite $N$ is good, since $N/p\ge3$. Every prime $N\ge5$ satisfies
        $N\equiv\pm1\pmod 6$, so every prime $N\ge6$ is good.
  \item[$k=4$:] From $3\le N/p<4$ we get $N/p=p=3$, so $N=9$. It is good, since $9\equiv1\pmod 8$.
  \item[$k=5$:] As for $k=4$, the only candidate is $N=9$. But $9<2k$, so here only primes are good.\qedhere
\end{itemize}
\end{proof}

\begin{corollary}
    For every $k\ge3$ there are infinitely many good pairs $(N,k)$.
\end{corollary}
\begin{proof}
    Every prime
$N\equiv\pm1\pmod{2k}$ satisfies \Cone\ and \Ctwo, and by Dirichlet's theorem there are infinitely
many such primes. 
\end{proof}
\subsection{The plan of the algorithms}\label{sec:plan}

It remains to provide the missing algorithms used in the proof of \cref{thm:2}. They have to make every
initial distribution $d$ satisfying \Ione\ and \Itwo\ fair. If $k\mid N$, \cref{alg:halving} does
this. If $k\nmid N$, the proof of \cref{thm:2} shows that $\gcd(d)=1$, and we distinguish two cases:
\begin{itemize}
  \item $T$ has exactly one odd field: \cref{alg:one} fixes the fields one at a time. A field with a
        single token acts as a \emph{piggy bank} that absorbs the right number of tokens
        from a field to be fixed.
  \item $T$ has at least two odd fields: now the odd fields are precious, and the
        piggy bank could let two odd fields interact, which turns both into even fields. Instead, in \cref{alg:several}, a field with two tokens serves as a \emph{measuring
        cup} that carries two tokens at a time without changing any parity. Once $\kodd(T)-1$ odd fields are
        fixed, \cref{alg:one} finishes the job.
\end{itemize}
The tools shared by these algorithms are collected in \cref{sec:tools}.

\subsection{Three tools}\label{sec:tools}

The first tool lets a field absorb a prescribed number of tokens from a chosen field.

\begin{figure}[tbp]
\centering
\begin{tikzpicture}[x=1cm, y=1cm, >=Stealth,
  fieldbox/.style={draw=akzent, rounded corners=3pt, fill=akzent!5,
                   minimum width=1.3cm, minimum height=1.3cm},
  tok/.style={fill=akzent!85!black}, mtok/.style={fill=movecol}]
  \node[anchor=east, align=right, font=\small] at (-0.90,0.00) {$U$\\[-1pt] {\footnotesize pays $D=6$}};
  \node[anchor=east, align=right, font=\small] at (-0.90,-1.95) {$P$\\[-1pt] {\footnotesize absorbs}};
  \node[anchor=east, align=right, font=\small] at (-0.90,-3.90) {$V$\\[-1pt] {\footnotesize reserve}};
  \node[fieldbox] at (0.00,0.00) {};
  \fill[tok] (-0.34,0.34) circle (0.105);
  \fill[tok] (0.00,0.34) circle (0.105);
  \fill[tok] (0.34,0.34) circle (0.105);
  \fill[tok] (-0.34,0.00) circle (0.105);
  \fill[tok] (0.00,0.00) circle (0.105);
  \fill[tok] (0.34,0.00) circle (0.105);
  \fill[tok] (-0.34,-0.34) circle (0.105);
  \fill[tok] (0.00,-0.34) circle (0.105);
  \node[font=\footnotesize] at (0.00,-0.89) {$8$};
  \node[fieldbox] at (0.00,-1.95) {};
  \fill[tok] (-0.34,-1.61) circle (0.105);
  \node[font=\footnotesize] at (0.00,-2.84) {$1$};
  \node[fieldbox] at (0.00,-3.90) {};
  \fill[tok] (-0.34,-3.56) circle (0.105);
  \fill[tok] (0.00,-3.56) circle (0.105);
  \fill[tok] (0.34,-3.56) circle (0.105);
  \fill[tok] (-0.34,-3.90) circle (0.105);
  \fill[tok] (0.00,-3.90) circle (0.105);
  \fill[mtok] (0.34,-3.90) circle (0.105);
  \node[font=\footnotesize] at (0.00,-4.79) {$6$};
  \node[fieldbox] at (2.85,0.00) {};
  \fill[tok] (2.51,0.34) circle (0.105);
  \fill[tok] (2.85,0.34) circle (0.105);
  \fill[tok] (3.19,0.34) circle (0.105);
  \fill[tok] (2.51,0.00) circle (0.105);
  \fill[tok] (2.85,0.00) circle (0.105);
  \fill[tok] (3.19,0.00) circle (0.105);
  \fill[mtok] (2.51,-0.34) circle (0.105);
  \fill[mtok] (2.85,-0.34) circle (0.105);
  \node[font=\footnotesize] at (2.85,-0.89) {$8$};
  \node[fieldbox] at (2.85,-1.95) {};
  \fill[tok] (2.51,-1.61) circle (0.105);
  \fill[tok] (2.85,-1.61) circle (0.105);
  \node[font=\footnotesize] at (2.85,-2.84) {$2$};
  \node[fieldbox] at (2.85,-3.90) {};
  \fill[tok] (2.51,-3.56) circle (0.105);
  \fill[tok] (2.85,-3.56) circle (0.105);
  \fill[tok] (3.19,-3.56) circle (0.105);
  \fill[tok] (2.51,-3.90) circle (0.105);
  \fill[tok] (2.85,-3.90) circle (0.105);
  \node[font=\footnotesize] at (2.85,-4.79) {$5$};
  \node[fieldbox] at (5.70,0.00) {};
  \fill[tok] (5.36,0.34) circle (0.105);
  \fill[tok] (5.70,0.34) circle (0.105);
  \fill[mtok] (6.04,0.34) circle (0.105);
  \fill[mtok] (5.36,0.00) circle (0.105);
  \fill[mtok] (5.70,0.00) circle (0.105);
  \fill[mtok] (6.04,0.00) circle (0.105);
  \node[font=\footnotesize] at (5.70,-0.89) {$6$};
  \node[fieldbox] at (5.70,-1.95) {};
  \fill[tok] (5.36,-1.61) circle (0.105);
  \fill[tok] (5.70,-1.61) circle (0.105);
  \fill[tok] (6.04,-1.61) circle (0.105);
  \fill[tok] (5.36,-1.95) circle (0.105);
  \node[font=\footnotesize] at (5.70,-2.84) {$4$};
  \node[fieldbox] at (5.70,-3.90) {};
  \fill[tok] (5.36,-3.56) circle (0.105);
  \fill[tok] (5.70,-3.56) circle (0.105);
  \fill[tok] (6.04,-3.56) circle (0.105);
  \fill[tok] (5.36,-3.90) circle (0.105);
  \fill[tok] (5.70,-3.90) circle (0.105);
  \node[font=\footnotesize] at (5.70,-4.79) {$5$};
  \node[fieldbox] at (8.55,0.00) {};
  \fill[tok] (8.21,0.34) circle (0.105);
  \fill[tok] (8.55,0.34) circle (0.105);
  \node[font=\footnotesize] at (8.55,-0.89) {$2$};
  \node[fieldbox] at (8.55,-1.95) {};
  \fill[tok] (8.21,-1.61) circle (0.105);
  \fill[tok] (8.55,-1.61) circle (0.105);
  \fill[tok] (8.89,-1.61) circle (0.105);
  \fill[tok] (8.21,-1.95) circle (0.105);
  \fill[tok] (8.55,-1.95) circle (0.105);
  \fill[tok] (8.89,-1.95) circle (0.105);
  \fill[tok] (8.21,-2.29) circle (0.105);
  \fill[tok] (8.55,-2.29) circle (0.105);
  \node[font=\footnotesize] at (8.55,-2.84) {$8$};
  \node[fieldbox] at (8.55,-3.90) {};
  \fill[tok] (8.21,-3.56) circle (0.105);
  \fill[tok] (8.55,-3.56) circle (0.105);
  \fill[tok] (8.89,-3.56) circle (0.105);
  \fill[tok] (8.21,-3.90) circle (0.105);
  \fill[tok] (8.55,-3.90) circle (0.105);
  \node[font=\footnotesize] at (8.55,-4.79) {$5$};
  \draw[->, thick, movecol] (0.75,-3.90) -- (2.10,-1.95);
  \node[font=\footnotesize, align=center, anchor=south] at (1.43,0.67) {$\delta_0=0$:\\ $V$ pays $1$};
  \draw[->, thick, movecol] (3.60,0.00) -- (4.95,-1.95);
  \node[font=\footnotesize, align=center, anchor=south] at (4.28,0.67) {$\delta_1=1$:\\ $U$ pays $2$};
  \draw[->, thick, movecol] (6.45,0.00) -- (7.80,-1.95);
  \node[font=\footnotesize, align=center, anchor=south] at (7.12,0.67) {$\delta_2=1$:\\ $U$ pays $4$};
\end{tikzpicture}
\caption{Binary absorption (\cref{lem:absorb}) with $m=1$ and $D=6=\bin{110}$. Each column shows one
state, and the arrows show the moves. The field $P$ receives $1$, $2$ and $4$ tokens in turn. The
binary digits of $D$ decide that $V$ pays the first amount and $U$ the other two, so $U$ pays exactly
$D=6$. The tokens that move next are drawn in red.}
\label{fig:absorb}
\end{figure}
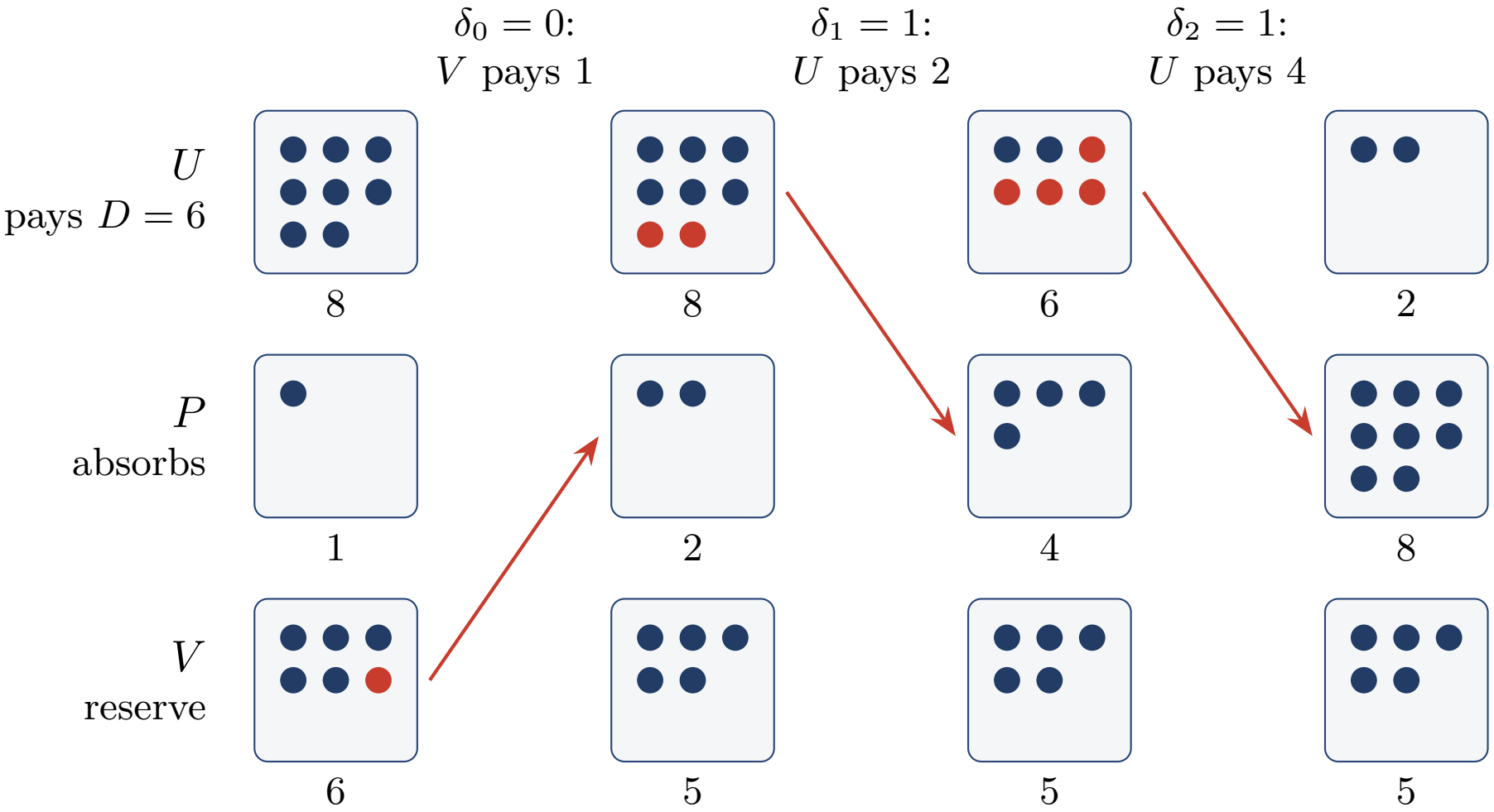

\begin{lemma}[Binary absorption]\label{lem:absorb}
Let a field $P$ hold $m\ge1$ tokens, and let $D\ge1$ have the binary expansion $D=\sum_{i=0}^{\ell-1}\delta_i2^i$
with $\delta_{\ell-1}=1$. Let $U$ and $V$ be two further fields, $U$ holding more than $Dm$ tokens and $V$
holding more than $(D-1)m$ tokens. Then in $\ell$ moves $P$ receives the amounts $m,2m,\dots,2^{\ell-1}m$ in
turn, where the amount $2^im$ is paid by $U$ if $\delta_i=1$ and by $V$ if $\delta_i=0$. Thus $U$ pays exactly
$Dm$, $V$ pays at most $(D-1)m$, $P$ ends with $2^\ell m$ tokens, and no field is emptied.
\end{lemma}

\begin{proof}
$U$ pays $\sum_i\delta_i2^im=Dm$, and $V$ pays $(2^\ell-1-D)m\le(D-1)m$, because $2^{\ell-1}\le D$. So both
payers end with at least one token. Before each move the payer still has to pay the current amount,
which equals the count of $P$. Since $\sum_{i=0}^{j-1} 2^i=2^j-1$ it is always possible to move the tokens to $P$.
\end{proof}

\Cref{fig:absorb} shows the lemma for $m=1$ and $D=6=\bin{110}$. The second tool concerns two fields with an odd total.

\begin{lemma}[Two-field game]\label{lem:twofield}
Let two fields $X$ and $Y$ hold $x\ge1$ and $y\ge1$ tokens with an odd total $M=x+y$, and make moves only
between $X$ and $Y$. Since $M$ is odd, the two counts are never equal, so there is always exactly one
possible move, and no field is emptied.
\begin{enumerate}[label=\textup{(\alph*)},ref=\textup{(\alph*)}]
  \item\label{lem:twofield:a} After a move, $X$ holds the number in $\{1,\dots,M-1\}$ that is
        congruent to $2x$ modulo $M$. So, modulo $M$, the count of $X$ doubles with every move.
  \item\label{lem:twofield:b} There is an $s\ge1$ with $2^s\equiv1\pmod M$. After $j$ moves, $X$
        holds the number in $\{1,\dots,M-1\}$ that is congruent to $2^jx$ modulo $M$.
  \item\label{lem:twofield:c} If $x$ is a power of $2$, then after a suitable number of moves $X$
        holds $\frac{M+1}2$ and $Y$ holds $\frac{M-1}2$ tokens.
\end{enumerate}
\end{lemma}

\begin{proof}
\ref{lem:twofield:a} If $x<y$, then $X$ doubles to $2x<M$. If $x>y$, then $Y$ doubles, and $X$ keeps
$x-y=2x-M\equiv2x\pmod M$.

\ref{lem:twofield:b} Since $M$ is odd, Euler's theorem gives $2^s\equiv1\pmod M$ for $s=\varphi(M)$.
The second statement follows from~\ref{lem:twofield:a}.

\ref{lem:twofield:c} Let $x=2^i$, and choose $j\ge0$ such that $s$ divides $i+j+1$. Then
$2\cdot2^{i+j}\equiv1\equiv2\cdot\frac{M+1}2\pmod M$, and since $2$ is invertible modulo $M$, we get
$2^{i+j}\equiv\frac{M+1}2\pmod M$. As $M\ge3$, the number $\frac{M+1}2$ lies in $\{1,\dots,M-1\}$, so after
$j$ moves $X$ holds exactly $\frac{M+1}2$ tokens.
\end{proof}

This lemma is also very useful for \cref{sec:two}, where only two fields are considered. The third tool uses an even
field as a measuring cup.

\begin{lemma}[Measuring cup]\label{lem:cup}
Let a field $Z$ hold a positive even number $c$ of tokens, let a field $P$ hold an odd number of tokens, and
let a third field $F$ hold more than $c$ tokens. Then one can reach the state in which $F$ holds $c$
tokens fewer and $P$ holds $c$ tokens more, while all other fields, $Z$ included, have their old
counts. No field is emptied, and no move is made between two odd fields. So the number of odd fields
does not change.
\end{lemma}

\begin{proof}
First $F$ pays $c$ tokens to $Z$, which then holds $2c$. Now $Z$ and $P$ hold $S=2c+d_P$ tokens, an
odd number, and we play the two-field game of $Z$ and $P$. Let $s\ge1$ with $2^s\equiv1\pmod S$
(\cref{lem:twofield}). After $s-1$ moves, $Z$ holds the number in $\{1,\dots,S-1\}$ that is congruent
to $2c\cdot2^{s-1}=2^s c$ modulo $S$. As $2^s c\equiv c\pmod S$, this number is $c$ itself. So $P$ holds $S-c=d_P+c$ tokens.

In the first move $Z$ is even, and during the two-field game exactly one of $Z$ and $P$ is odd,
because their total is odd. So no move is made between two odd fields, and by \cref{inv:parity} the
number of odd fields does not change.
\end{proof}

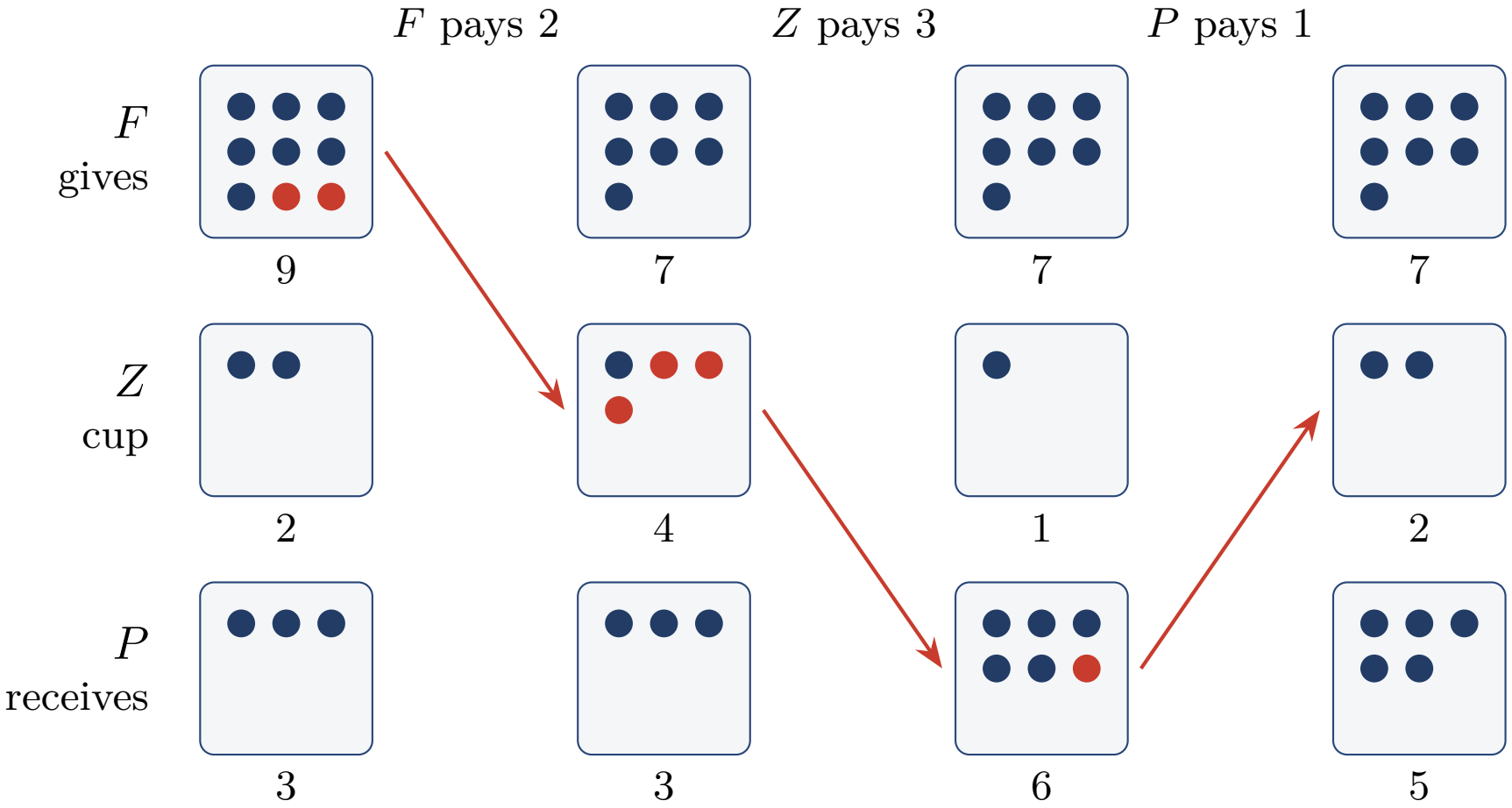
\begin{figure}[tbp]
\centering
\begin{tikzpicture}[x=1cm, y=1cm, >=Stealth,
  fieldbox/.style={draw=akzent, rounded corners=3pt, fill=akzent!5,
                   minimum width=1.3cm, minimum height=1.3cm},
  tok/.style={fill=akzent!85!black}, mtok/.style={fill=movecol}]
  \node[anchor=east, align=right, font=\small] at (-0.90,0.00) {$F$\\[-1pt] {\footnotesize gives}};
  \node[anchor=east, align=right, font=\small] at (-0.90,-1.95) {$Z$\\[-1pt] {\footnotesize cup}};
  \node[anchor=east, align=right, font=\small] at (-0.90,-3.90) {$P$\\[-1pt] {\footnotesize receives}};
  \node[fieldbox] at (0.00,0.00) {};
  \fill[tok] (-0.34,0.34) circle (0.105);
  \fill[tok] (0.00,0.34) circle (0.105);
  \fill[tok] (0.34,0.34) circle (0.105);
  \fill[tok] (-0.34,0.00) circle (0.105);
  \fill[tok] (0.00,0.00) circle (0.105);
  \fill[tok] (0.34,0.00) circle (0.105);
  \fill[tok] (-0.34,-0.34) circle (0.105);
  \fill[mtok] (0.00,-0.34) circle (0.105);
  \fill[mtok] (0.34,-0.34) circle (0.105);
  \node[font=\footnotesize] at (0.00,-0.89) {$9$};
  \node[fieldbox] at (0.00,-1.95) {};
  \fill[tok] (-0.34,-1.61) circle (0.105);
  \fill[tok] (0.00,-1.61) circle (0.105);
  \node[font=\footnotesize] at (0.00,-2.84) {$2$};
  \node[fieldbox] at (0.00,-3.90) {};
  \fill[tok] (-0.34,-3.56) circle (0.105);
  \fill[tok] (0.00,-3.56) circle (0.105);
  \fill[tok] (0.34,-3.56) circle (0.105);
  \node[font=\footnotesize] at (0.00,-4.79) {$3$};
  \node[fieldbox] at (2.85,0.00) {};
  \fill[tok] (2.51,0.34) circle (0.105);
  \fill[tok] (2.85,0.34) circle (0.105);
  \fill[tok] (3.19,0.34) circle (0.105);
  \fill[tok] (2.51,0.00) circle (0.105);
  \fill[tok] (2.85,0.00) circle (0.105);
  \fill[tok] (3.19,0.00) circle (0.105);
  \fill[tok] (2.51,-0.34) circle (0.105);
  \node[font=\footnotesize] at (2.85,-0.89) {$7$};
  \node[fieldbox] at (2.85,-1.95) {};
  \fill[tok] (2.51,-1.61) circle (0.105);
  \fill[mtok] (2.85,-1.61) circle (0.105);
  \fill[mtok] (3.19,-1.61) circle (0.105);
  \fill[mtok] (2.51,-1.95) circle (0.105);
  \node[font=\footnotesize] at (2.85,-2.84) {$4$};
  \node[fieldbox] at (2.85,-3.90) {};
  \fill[tok] (2.51,-3.56) circle (0.105);
  \fill[tok] (2.85,-3.56) circle (0.105);
  \fill[tok] (3.19,-3.56) circle (0.105);
  \node[font=\footnotesize] at (2.85,-4.79) {$3$};
  \node[fieldbox] at (5.70,0.00) {};
  \fill[tok] (5.36,0.34) circle (0.105);
  \fill[tok] (5.70,0.34) circle (0.105);
  \fill[tok] (6.04,0.34) circle (0.105);
  \fill[tok] (5.36,0.00) circle (0.105);
  \fill[tok] (5.70,0.00) circle (0.105);
  \fill[tok] (6.04,0.00) circle (0.105);
  \fill[tok] (5.36,-0.34) circle (0.105);
  \node[font=\footnotesize] at (5.70,-0.89) {$7$};
  \node[fieldbox] at (5.70,-1.95) {};
  \fill[tok] (5.36,-1.61) circle (0.105);
  \node[font=\footnotesize] at (5.70,-2.84) {$1$};
  \node[fieldbox] at (5.70,-3.90) {};
  \fill[tok] (5.36,-3.56) circle (0.105);
  \fill[tok] (5.70,-3.56) circle (0.105);
  \fill[tok] (6.04,-3.56) circle (0.105);
  \fill[tok] (5.36,-3.90) circle (0.105);
  \fill[tok] (5.70,-3.90) circle (0.105);
  \fill[mtok] (6.04,-3.90) circle (0.105);
  \node[font=\footnotesize] at (5.70,-4.79) {$6$};
  \node[fieldbox] at (8.55,0.00) {};
  \fill[tok] (8.21,0.34) circle (0.105);
  \fill[tok] (8.55,0.34) circle (0.105);
  \fill[tok] (8.89,0.34) circle (0.105);
  \fill[tok] (8.21,0.00) circle (0.105);
  \fill[tok] (8.55,0.00) circle (0.105);
  \fill[tok] (8.89,0.00) circle (0.105);
  \fill[tok] (8.21,-0.34) circle (0.105);
  \node[font=\footnotesize] at (8.55,-0.89) {$7$};
  \node[fieldbox] at (8.55,-1.95) {};
  \fill[tok] (8.21,-1.61) circle (0.105);
  \fill[tok] (8.55,-1.61) circle (0.105);
  \node[font=\footnotesize] at (8.55,-2.84) {$2$};
  \node[fieldbox] at (8.55,-3.90) {};
  \fill[tok] (8.21,-3.56) circle (0.105);
  \fill[tok] (8.55,-3.56) circle (0.105);
  \fill[tok] (8.89,-3.56) circle (0.105);
  \fill[tok] (8.21,-3.90) circle (0.105);
  \fill[tok] (8.55,-3.90) circle (0.105);
  \node[font=\footnotesize] at (8.55,-4.79) {$5$};
  \draw[->, thick, movecol] (0.75,0.00) -- (2.10,-1.95);
  \node[font=\footnotesize, align=center, anchor=south] at (1.43,0.67) {$F$ pays $2$};
  \draw[->, thick, movecol] (3.60,-1.95) -- (4.95,-3.90);
  \node[font=\footnotesize, align=center, anchor=south] at (4.28,0.67) {$Z$ pays $3$};
  \draw[->, thick, movecol] (6.45,-3.90) -- (7.80,-1.95);
  \node[font=\footnotesize, align=center, anchor=south] at (7.12,0.67) {$P$ pays $1$};
\end{tikzpicture}
\caption{The measuring cup (\cref{lem:cup}) with $c=2$. First $F$ pays $2$ tokens to the cup $Z$.
Then $Z$ and $P$, which together hold the odd number $7$, play the two-field game until $Z$ holds $2$
tokens again. In the end two tokens have traveled from $F$ to $P$, and no move was made between two
odd fields. The tokens that move next are drawn in red.}
\label{fig:cup}
\end{figure}

\Cref{fig:cup} shows the cup for $c=2$, starting from $9$, $2$ and $3$ tokens on $F$, $Z$ and $P$.

\subsection{One odd target field}\label{sec:alg3}

This subsection provides \cref{alg:one}, which the proof of \cref{thm:2} uses if the fair state has
exactly one odd field. So in this subsection $k\ge3$, and $T$ has exactly one odd field. In particular $k\nmid N$, because the
equal distribution has either no odd field or $k$ of them. Let ${\qeven}$ be the even and ${\qodd}$
the odd number among $q$ and $q+1$. Then $T$ consists of $k-1$ fields with ${\qeven}$ tokens and one field
with ${\qodd}$ tokens, and $N=(k-1){\qeven}+{\qodd}$ is odd. First we show how to produce a field with a single token.
The idea is Euclid's algorithm: reduce a count modulo the smallest one.

\begin{lemma}[A field with one token]\label{lem:onetoken}
Let at least three fields hold positive counts with an odd total and greatest common divisor $1$.
Then, with moves among these fields, one can reach a state in which one of them holds exactly one
token. No field is emptied.
\end{lemma}

\begin{proof}
Let $m$ be the smallest count, on a field $P$, and suppose that $m\ge2$. We show that the smallest
count can be lowered. Since the total is odd, the greatest common divisor of the counts is odd. It was
$1$ at the start, and odd divisors do not change (\cref{inv:odd}), so it always stays $1$. Hence some field $U$ holds a count $d_U>m$ that is not a multiple of $m$. Let $V$
be a third field. We first arrange that $d_V\ge d_U$. If $d_V<d_U$ and $m\nmid d_V$, we exchange the
names of $U$ and $V$. If $d_V<d_U$ and $m\mid d_V$, we let $U$ pay $d_V$ tokens to $V$ as long as
$d_U>d_V$. Then $d_V$ stays a multiple of $m$ and $d_U$ a non-multiple, so $d_U\ne d_V$ throughout,
and after finitely many moves $d_U<d_V$. If now $d_U<m$, the smallest count has already dropped.

Otherwise $d_U>m$ is not a multiple of $m$, and $d_V\ge d_U$. Let $P$ absorb $Dm$ tokens from $U$
with $V$ as reserve, where $D=\lfloor d_U/m\rfloor$ (\cref{lem:absorb}). This is possible, since
$d_U>Dm$ and $d_V\ge d_U>(D-1)m$. Afterwards $U$ holds $d_U-Dm$, which is the remainder of $d_U$
modulo $m$, a positive number smaller than $m$. So the
smallest count drops in every round, and after finitely many rounds it is $1$.
\end{proof}

\paragraph{Core idea.} We fix the fields one at a time: a field holding exactly ${\qeven}$ tokens is
\emph{retired} and never touched again. To cut a field $U$ down to exactly ${\qeven}$ tokens, we use a field
$P$ with a single token as a piggy bank. $P$ absorbs the amounts $1,2,4,\dots$, and for each amount
we choose whether $U$ or a helper $V$ pays it, according to the binary digits of $d_U-{\qeven}$. In this way
we take exactly the right number of tokens from $U$. When only two fields are left, they hold
${\qeven}+{\qodd}=2q+1$ tokens, an odd number, and the two-field game (\cref{lem:twofield}\ref{lem:twofield:c}) brings them to $q$ and $q+1$.

\begin{algo}{Piggy bank: one odd target field}{one}
\textbf{Input:} an initial distribution $d$ with \mbox{$\gcd(d)=1$}, where $k\ge3$, $k\nmid N$, and the
fair state has exactly one odd field.\\
\textbf{Output:} the fair state.\\[2pt]
At the beginning all fields are \emph{active}. Retired fields hold ${\qeven}$ tokens and are never touched
again. Repeat Steps 1 to 3 as long as at least three fields are active:
\begin{steps}
\item[Step 1 (piggy bank).] Make an active field $P$ hold exactly one token (\cref{lem:onetoken},
  applied to the active fields).
\item[Step 2 (two large fields).] Let $V$ and $U$ be the active fields other than $P$ with the largest
  and the second largest count. As long as $d_U<{\qeven}$, let $V$ pay $d_U$ tokens to $U$. Then rename the
  two, if necessary, so that ${\qeven}\le d_U\le d_V$.
\item[Step 3 (cut $U$ to ${\qeven}$).] Let $D=d_U-{\qeven}$. If $D\ge1$, let $P$ absorb the amounts $1,2,4,\dots$
  (\cref{lem:absorb} and \cref{fig:absorb}), with $U$ paying exactly $D$
  and $V$ paying the rest. Now $U$ holds ${\qeven}$ tokens:
  retire it. $P$ holds a power of $2$.
\item[Step 4 (the last two fields).] Two active fields are left: $P$, which holds a power of $2$, and
  one more. Play the two-field game (\cref{lem:twofield}\ref{lem:twofield:c}) on them until they hold $q$ and $q+1$ tokens.
\end{steps}
\end{algo}

\begin{proof}[Correctness of \cref{alg:one}]
Let $k'\ge3$ be the number of active fields. Their fair state consists of $k'-1$ fields with
${\qeven}$ and one field with ${\qodd}$ tokens, so they hold $(k'-1){\qeven}+{\qodd}\ge k'{\qeven}-1$
tokens, since ${\qodd}\ge{\qeven}-1$.

\emph{Step 1.} Here the condition $\gcd(d)=1$ enters, because \cref{lem:onetoken} needs greatest
common divisor $1$ for the active counts. In the first round the active counts are those of $d$. Later,
the active fields hold $N-j{\qeven}$ tokens, where $j$ is the number of retired fields. This number is
odd, since $N$ is odd. So the greatest common divisor of the active counts is odd, and it divides the power of $2$ on
$P$. Hence, it is $1$ in every round.

\emph{Step 2.} If $d_U\ge{\qeven}$, there is nothing to do. Otherwise the $k'-3$ active fields other
than $P$, $U$ and $V$ hold at most ${\qeven}-1$ tokens each, and $P$ holds one, so
\[
  d_U+d_V\;\ge\;(k'{\qeven}-1)-1-(k'-3)({\qeven}-1)\;=\;3{\qeven}+k'-5\;\ge\;3{\qeven}-2.
\]
The moves of Step~2 do not change this sum. Before each move we have $d_U\le{\qeven}-1$ and hence
$d_V\ge2{\qeven}-1>d_U$, so the move is allowed and empties no field. When the loop stops,
${\qeven}\le d_U\le2{\qeven}-2$ and $d_V\ge(3{\qeven}-2)-(2{\qeven}-2)={\qeven}$.

\emph{Step 3.} If $D\ge1$, apply \cref{lem:absorb} with $m=1$: $U$ holds
${\qeven}+D>D$ tokens, and $V$ holds at least $d_U={\qeven}+D>D-1$ tokens. So $U$ pays exactly $D$
and keeps ${\qeven}$. In any case $P$ ends with a power of $2$.

\emph{Step 4.} Each round retires one field, so after $k-2$ rounds two active fields remain, and one of
them is $P$, which holds a power of $2$. Here we use that $T$ has exactly one odd field: the two
fields hold $N-(k-2){\qeven}={\qeven}+{\qodd}=2q+1$ tokens, an odd number. So by
\cref{lem:twofield}\ref{lem:twofield:c} the two-field game brings $P$ to $q+1$ and the other field to
$q$ (possibly the pair is fair even earlier). Together with the $k-2$ retired fields, which hold ${\qeven}$,
this is the fair state, because $\{q,q+1\}=\{{\qeven},{\qodd}\}$.
\end{proof}

\paragraph{Number of moves.} Consider a round with $k'$ active fields. Their smallest count is at most
$N/k'$, and every round in the proof of \cref{lem:onetoken} lowers it and takes at most $2\log_2N$
moves. So Step~1 takes fewer than $2(N/k')\log_2N$ moves in this round. Since $k'$ runs through
$k,k-1,\dots,3$, all executions of Step~1 together take fewer than
\[
  \sum_{k'=3}^{k}\frac{2N\log_2N}{k'}\;=\;2N\log_2N\Bigl(\frac13+\frac14+\dots+\frac1k\Bigr)\;<\;2N\log_2N\,\ln k
\]
moves, because the harmonic sum $1+1/2+\dots+1/k$ is at most $1+\ln k$. Steps~2 and~3 take at most
$2\log_2N+1$ moves per round, and Step~4 takes fewer than $N$ moves (proof of \cref{lem:twofield}).
Hence, \cref{alg:one} makes $\mathcal{O}(N\log k\log N)$ moves altogether.

\Cref{alg:one} only moves tokens between the fields it is applied to. So it works for every set of at
least three fields whose counts are positive and have greatest common divisor $1$, provided that the
fair state of these fields, for their total number of tokens, has exactly one odd field.
\Cref{alg:several} uses it in this way.

\subsection{Several odd target fields}\label{sec:alg4}

This subsection provides \cref{alg:several}, which the proof of \cref{thm:2} uses if the fair state
has at least two odd fields. So in this subsection $k\ge3$, $k\nmid N$, and $2\le\kodd(T)$. Let
${\qodd}$ be the odd and ${\qeven}$ the even number among $q$ and $q+1$. Then $T$ consists of
$\kodd(T)$ fields with ${\qodd}$ tokens and $\keven(T)=k-\kodd(T)$ fields with ${\qeven}$ tokens. Since
$k\nmid N$, both numbers occur in $T$, so $1\le\keven(T)$. First we show how to produce a field with two
tokens without losing an odd field.

\begin{lemma}[A field with two tokens]\label{lem:twotoken}
Let $k\ge3$, and let a state with positive counts and greatest common divisor $1$ have at least one
even and at least two odd fields. Then one can reach a state in which some field holds exactly two
tokens, without emptying a field and without changing the number of odd fields.
\end{lemma}

\begin{proof}
We only use the measuring cup (\cref{lem:cup}) and moves between an odd and an even field. So by
\cref{inv:parity} the number of odd fields never changes, and there are always at least two odd fields.
Hence the greatest common divisor of the counts is odd, and since odd divisors do not change
(\cref{inv:odd}), it stays $1$. Let $c$ be the smallest even count, on a field $Z$, and suppose that $c\ge4$. We show how to produce an
even count smaller than $c$. Repeating this, we reach $c=2$.

\emph{Case 1: some even count $d_F$ is not a multiple of $c$.} Using $Z$ as a measuring cup, carry $c$
tokens from $F$ to an odd field as long as $F$ holds more than $c$ tokens. Then $F$ holds $d_F\bmod c$,
an even number between $2$ and $c-2$.

\emph{Case 2: all even counts are multiples of $c$.} Then some odd field $F$ has a remainder
$\rho=d_F\bmod c$ different from $c/2$. Otherwise every count would be a multiple of $c/2\ge2$, which
is impossible, since the greatest common divisor is $1$. Using $Z$ as a measuring cup, carry $c$
tokens from $F$ to another odd field as long as $F$ holds more than $c$ tokens. Then $F$ holds $\rho$.
Now $Z$ pays $\rho$ to $F$, so $F$ holds $2\rho$ and $Z$ holds $c-\rho$. If $\rho<c/2$, then $2\rho<c$
is the desired even count. If $\rho>c/2$, then $F$ pays $c-\rho$ back to $Z$ (this is allowed, since
$2\rho>c-\rho$), and $Z$ holds the even number $2(c-\rho)<c$. Both moves are between an odd and an
even field.
\end{proof}

\paragraph{Core idea.} Now the odd fields are precious: by \cref{inv:parity} they can only get lost,
and we need $\kodd(T)$ of them at the end. So we must not let two odd fields interact unless we can afford
it. The piggy bank of \cref{alg:one} would do exactly that, but a field $Z$ with two tokens can be
used instead: as a measuring cup (\cref{lem:cup}) it carries two tokens at a time onto an odd field
and changes no parity. With it we bring $\kodd(T)-1$ odd fields to exactly ${\qodd}$ tokens. The remaining fields
then have a fair state with a single odd field, and \cref{alg:one} finishes.

\begin{algo}{Measuring cup: several odd target fields}{several}
\textbf{Input:} an initial distribution $d$ with $\gcd(d)=1$ and $\kodd(T)\le\kodd(d)$, where $k\ge3$,
$k\nmid N$, and the fair state has at least two odd fields.\\
\textbf{Output:} the fair state.
\begin{steps}
\item[Step 0 (an even field).] If all fields are odd, make a move between two fields with different
  counts. Both become even.
\item[Step 1 (measuring cup).] Make a field $Z$ hold exactly two tokens (\cref{lem:twotoken}).
\item[Step 2 ($\kodd(T)-1$ fields with ${\qodd}$ tokens).] Choose odd fields $P_1,\dots,P_{\kodd(T)-1}$ and one more odd
  field $Y$. From now on, only use $Z$ as a measuring cup (\cref{lem:cup} with $c=2$ and \cref{fig:cup}),
  which carries two tokens onto an odd field.
  \begin{algcases}
    \item[(a) Lower:] as long as some $P_i$ holds more than ${\qodd}$ tokens, carry two tokens from $P_i$ to
      $Y$.
    \item[(b) Raise:] for $i=1,\dots,\kodd(T)-1$: as long as $P_i$ holds fewer than ${\qodd}$ tokens, carry two
      tokens to $P_i$ from any field other than $Z,P_1,\dots,P_i$ that holds at least three tokens.
  \end{algcases}
\item[Step 3 (finish).] Retire $P_1,\dots,P_{\kodd(T)-1}$. If $\keven(T)\ge2$, apply \cref{alg:one} to the remaining
  $\keven(T)+1$ fields. If $\keven(T)=1$, only $Z$ and $Y$ remain. Play the two-field game on them until they hold $q$
  and $q+1$ tokens.
\end{steps}
\end{algo}

\begin{proof}[Correctness of \cref{alg:several}]
\emph{Step 0.} If all fields are odd, then $k\equiv N\equiv\kodd(T)\pmod 2$, and $\kodd(T)\le k-1$,
since $T$ has an even field. Hence $\kodd(T)\le k-2$. Not all counts are equal, because $k\nmid N$. A
move between two fields with odd counts $x<y$ gives $2x$ and $y-x$, both even, and leaves $k-2$ odd
fields, where $\kodd(T)\le k-2$. If not all fields are odd, nothing happens, and there are
$\kodd(d)$ odd fields, where $\kodd(T)\le\kodd(d)$ by the input. Here \Itwo\ enters. In any case,
after Step~0 there are at least one even and at least $\kodd(T)$ odd fields, and the greatest common
divisor is still $1$.

\emph{Step 1.} \Cref{lem:twotoken} needs greatest common divisor $1$ and at least two odd fields.
Both hold after Step~0, since $2\le\kodd(T)$. The lemma does not change the number of odd fields.

\emph{Step 2.} There are still at least $\kodd(T)$ odd fields, so $P_1,\dots,P_{\kodd(T)-1}$ and
$Y$ can be chosen. Each use of the cup carries two tokens from a field with at least three tokens onto
an odd field and changes no parity. So no move of Steps~1 and~2 is made between two odd fields, and by
\cref{inv:parity} not a single odd field is lost. In~(a), $P_i$ holds more than ${\qodd}$ tokens, and since both
numbers are odd, at least ${\qodd}+2\ge3$. So steps of two end exactly at ${\qodd}$. This holds for
raising in~(b) as well, provided a donor exists. If ${\qodd}=1$, nothing needs raising, so let
${\qodd}\ge3$. Suppose that, while $P_i$ holds fewer than ${\qodd}$ tokens, no field other
than $Z,P_1,\dots,P_i$ held three or more tokens. Then the $k-i$ fields other than $P_1,\dots,P_i$,
among them $Z$, would hold at most two tokens each, while $P_1,\dots,P_{i-1}$ hold ${\qodd}$ each and
$P_i$ holds fewer. With $k-i=(\kodd(T)-i)+\keven(T)$, ${\qodd}\ge3$ and ${\qeven}\ge2$ this gives
\[
  N\;<\;i{\qodd}+2(k-i)\;\le\;i{\qodd}+3(\kodd(T)-i)+2\keven(T)\;\le\;\kodd(T){\qodd}+\keven(T){\qeven}\;=\;N,
\]
which is impossible.

\emph{Step 3.} The remaining $\keven(T)+1$ fields hold $N-(\kodd(T)-1){\qodd}={\qodd}+\keven(T){\qeven}$ tokens, an odd number, and
their counts are positive, since no field has been emptied. Their fair state
consists of one field with ${\qodd}$ and $\keven(T)$ fields with ${\qeven}$ tokens, and the greatest common divisor of their
counts is $1$, because it is odd and divides the $2$ on $Z$. If $\keven(T)\ge2$, \cref{alg:one} brings them to
their fair state. If $\keven(T)=1$, the fields $Z$ and $Y$ hold ${\qodd}+{\qeven}=2q+1$ tokens, and $Z$ holds $2$, a power
of $2$. By \cref{lem:twofield}\ref{lem:twofield:c} they reach $q$ and $q+1$. Together with
$P_1,\dots,P_{\kodd(T)-1}$ this is the fair state.
\end{proof}

\paragraph{Number of moves.} One use of the measuring cup consists of one move from $F$ to $Z$ and
$s-1$ moves of the two-field game, where we may take $s=\varphi(S)\le S-1$ (\cref{lem:twofield}).
Since $S<N$, one use takes fewer than $N$ moves. We count the uses of the cup in Steps~1 and~2.

\emph{Step 1.} The smallest even count $c$ drops in every round in the proof of \cref{lem:twotoken},
so different rounds have different values $c=2j$ with $2\le j\le N/2$. A round carries $c$ tokens
away from $F$ with each use, so it uses the cup at most $N/c$ times. All rounds together use it at most
\[
  \sum_{j=2}^{\lfloor N/2\rfloor}\frac{N}{2j}\;=\;\frac N2\Bigl(\frac12+\frac13+\dots+\frac1{\lfloor N/2\rfloor}\Bigr)\;<\;\frac N2\ln N
\]
times, by the bound for the harmonic sum used for \cref{alg:one}.

\emph{Step 2.} Part~(a) lowers the fields $P_i$, which hold fewer than $N$ tokens together, by two
tokens per use. Part~(b) raises each $P_i$ by two tokens per use up to ${\qodd}$, and
$(\kodd(T)-1){\qodd}<N$. So each part uses the cup fewer than $N/2$ times.

Altogether, the cup is used fewer than $\frac N2\ln N+N$ times, with fewer than $N$ moves each. The
remaining moves are at most one in Step~0, at most two per round of Step~1 in Case~2, and the moves of
Step~3. These are $\mathcal{O}(N\log k\log N)$ by the bound for \cref{alg:one}, or fewer than $N$ for
the two-field game. So \cref{alg:several} makes $\mathcal{O}(N^2\log N)$ moves.

\section{Two fields \texorpdfstring{$k=2$}{k = 2}}\label{sec:two}

For $k=2$ and even $N$ the goal is the equal distribution, and \cref{thm:1} applies: $(2n,2)$ is good
if and only if $n$ is a power of $2$. For odd $N=2q+1$ the two counts are always different, and in
every state exactly one move is possible: the smaller field doubles. So the whole game is the
two-field game of \cref{lem:twofield}, and number theory takes over.

\begin{proposition}\label{prop:two}
Let $k=2$, and let $N=2q+1$ be odd.
\begin{enumerate}[label=\textup{(\alph*)},ref=\textup{(\alph*)}]
  \item\label{prop:two:a} The initial distribution $(x,N-x)$ can be made fair if and only if
        $x\equiv\pm2^i\pmod N$ for some $i\ge0$.
  \item\label{prop:two:b} $(N,2)$ is good if and only if $N$ is a prime and $2$ or $-2$ is a primitive
        root modulo $N$. Equivalently, every number in $\{1,\dots,N-1\}$ is congruent to $2^i$ or $-2^i$
        modulo $N$ for some $i\ge0$.
\end{enumerate}
\end{proposition}

\begin{proof}
\ref{prop:two:a} By \cref{lem:twofield}, the count of $\F1$ runs through the residues of $2^jx$
modulo $N$, $j\ge0$, periodically with a period $s$ such that $2^s\equiv1 \pmod N$. The state is fair if $\F1$
holds $q+1$ or $q$, and we have $q+1\equiv2^{s-1}\pmod N$ and $q\equiv-2^{s-1}\pmod N$. So
$(x,N-x)$ can be made fair if and only if $2^jx\equiv\pm2^{s-1}\pmod N$ for some $j\ge0$, that is, if and
only if $x\equiv\pm2^i\pmod N$ for some $i\ge0$ (exponents can be taken modulo $s$).

\ref{prop:two:b}
\emph{Notation.} Since $N$ is odd, $2$ is invertible modulo $N$. Let $s$ be the order of $2$ modulo $N$,
that is, the smallest $s\ge1$ with $2^s\equiv1\pmod N$, and put
\[
  H=\{\,2^i \bmod N : i\in\mathbb{N}_0\,\},
  \qquad
  -H=\{\,(-h) \bmod N : h\in H\,\}.
\]
We use three elementary facts.
\begin{enumerate}[label=\textup{(H\arabic*)},ref=\textup{(H\arabic*)}]
  \item\label{prop:two:H1} $|H|=|{-H}|=s$. Indeed, $2^i\equiv2^{i \bmod s}\pmod N$ for all $i\ge0$, and
        $2^0,\dots,2^{s-1}$ are pairwise distinct modulo $N$: if $2^i\equiv2^j\pmod N$ with $0\le i<j<s$, then
        $2^{j-i}\equiv1\pmod N$ with $0<j-i<s$, contradicting the minimality of $s$. 
  \item\label{prop:two:H2} $H$ is closed under multiplication and contains the inverse of each of its
        elements, since $2^i\cdot2^j=2^{i+j}$ and $2^i\cdot2^{s-i}=2^s\equiv1\pmod N$ for $0\le i\le s$.
  \item\label{prop:two:H3} Every element of $H\cup(-H)$ is invertible modulo $N$ (it is $\pm$ a power of
        the invertible element $2$), hence coprime to $N$.
\end{enumerate}
Recall that an integer is a primitive root modulo a prime $N$ if its powers run through all of
$\{1,\dots,N-1\}$, that is, if its order modulo $N$ is $N-1$. In particular, $2$ is a primitive root if and only if
$H=\{1,\dots,N-1\}$, that is, if and only if $s=N-1$.

\emph{Reformulation via \ref{prop:two:a}.}
Applying \ref{prop:two:a} to every initial distribution $(x,N-x)$ with $1\le x\le N-1$, we see that
$(N,2)$ is good if and only if every such $x$ is congruent to $2^i$ or to $-2^i$ modulo $N$ for some $i\ge0$, that is,
if and only if
\begin{equation}\tag{$\ast$}\label{eq:two:cover}
  \{1,\dots,N-1\}\subseteq H\cup(-H).
\end{equation}
So we have to show:
\eqref{eq:two:cover} holds if and only if $N$ is prime and $2$ or $-2$ is a primitive root modulo $N$.

\emph{$(\Rightarrow)$ Let $(N,2)$ be good, so that \eqref{eq:two:cover} holds.}

\emph{(i) $N$ is prime.} Suppose $N=ab$ with $1<a<N$. Then
$a\in\{1,\dots,N-1\}$, but $\gcd(a,N)=a>1$, so $a\notin H\cup(-H)$ by \ref{prop:two:H3}. This contradicts
\eqref{eq:two:cover}.

Hence $N$ is prime. Consequently, $\mathbb{Z}/N\mathbb{Z}$ is a field, and $s$ divides $N-1$, because
$2^{N-1}\equiv1\pmod N$ by Fermat's little theorem.

\emph{(ii) $2$ or $-2$ is a primitive root modulo $N$.} If $2$ is a primitive root, we are done. So assume
that $2$ is not a primitive root, that is, $s<N-1$. We show in four steps that then $-2$ is a primitive root.
\begin{enumerate}[label=\textit{Step~\arabic*:},ref=\arabic*,wide]
  \item\label{prop:two:s1} $s=\frac{N-1}2$.
        By \eqref{eq:two:cover} and \ref{prop:two:H1},
        \[
          N-1\le|H\cup(-H)|\le|H|+|{-H}|=2s,
        \]
        so $s\ge\frac{N-1}2$. On the other hand, $s$ is a divisor of $N-1$ with $s<N-1$, so
        $s\le\frac{N-1}2$.
  \item\label{prop:two:s2} $-1\notin H$.
        Assume $-1\in H$. By \ref{prop:two:H2}, $-h=(-1)\cdot h\in H$ for every $h\in H$, so $-H\subseteq H$, and
        $H\cup(-H)=H$ has only $s<N-1$ elements, contradicting \eqref{eq:two:cover}.
  \item\label{prop:two:s3} $s$ is odd.
        Suppose $s$ is even and put $y=2^{s/2}\in H$. Then $y^2=2^s\equiv1\pmod N$, but $y\not\equiv1\pmod N$, since
        $0<\frac s2<s$ and $s$ is the order of $2$. As $\mathbb{Z}/N\mathbb{Z}$ is a field,
        $(y-1)(y+1)=y^2-1\equiv0\pmod N$ implies $y\equiv-1\pmod N$. Thus $-1\in H$, contradicting
        Step~\ref{prop:two:s2}.
  \item\label{prop:two:s4} $-2$ has order $N-1$.
        First, $(-2)^{2s}=(2^s)^2\equiv1\pmod N$. Now let $j\ge1$ with $(-2)^j=(-1)^j2^j\equiv1\pmod N$.
        If $j$ were odd, then $-2^j\equiv1\pmod N$, so $-1\equiv(2^j)^{-1}\pmod N$, and thus $-1\in H$ by
        \ref{prop:two:H2}, contradicting Step~\ref{prop:two:s2}. Hence $j$ is even, and then
        $2^j\equiv(-2)^j\equiv1\pmod N$, so
        $s\mid j$. Since $2\mid j$, $s\mid j$ and $s$ is odd by Step~\ref{prop:two:s3}, we get $2s\mid j$.
        Therefore the order of $-2$ is exactly $2s$, which equals $N-1$ by Step~\ref{prop:two:s1}.
\end{enumerate}
So $-2$ is a primitive root modulo $N$.

\emph{$(\Leftarrow)$ Let $N$ be prime, and let $2$ or $-2$ be a primitive root modulo $N$.}
We verify \eqref{eq:two:cover}; then $(N,2)$ is good by the reformulation above.
If $2$ is a primitive root, then $H=\{1,\dots,N-1\}$. If $-2$ is a primitive root, then every
$x\in\{1,\dots,N-1\}$ satisfies $x\equiv(-2)^i=(-1)^i2^i\pmod N$ for some $i\ge0$, so $x\in H$ if $i$ is even and
$x\in -H$ if $i$ is odd. In both cases \eqref{eq:two:cover} holds.
\end{proof}

For example, $N=17$ is a prime, but $2$ and $-2$ both have order $8$ modulo $17$. The initial
distribution $(3,14)$ satisfies \Ione\ and \Itwo, but it runs through the cycle
\[
  (3,14)\to(6,11)\to(12,5)\to(7,10)\to(14,3)\to(11,6)\to(5,12)\to(10,7)\to(3,14)
\]
and never reaches $(8,9)$ or $(9,8)$. So for two fields the conditions \Ione\ and \Itwo\ are not
sufficient.

\begin{corollary}\label{cor:twoinfinite}
There are infinitely many odd $N$ for which $(N,2)$ is good.
\end{corollary}

\begin{proof}
By \cref{prop:two}\ref{prop:two:b}, every prime $N$ for which $2$ is a primitive root is good. Artin's
conjecture on primitive roots predicts infinitely many such primes. Hooley~\cite{Hooley} proved this
under the Riemann hypothesis for the Dedekind zeta functions of the fields
$\mathbb{Q}(\zeta_n,2^{1/n})$. This is a special case of the extended Riemann hypothesis, which states
the Riemann hypothesis for the Dedekind zeta function of every number field and was recently
proved~\cite{ERH}.
\end{proof}

Hooley's argument even shows that the primes for which $2$ is a primitive root have density
$0.3739\ldots$ among all primes, Artin's constant (see the survey~\cite{Moree}). The proof of the
extended Riemann hypothesis in~\cite{ERH} comes with a formalization in the proof assistant Lean,
which has been checked independently~\cite{RubinsteinERH}. A few weeks earlier, the Riemann
hypothesis for Dirichlet $L$-functions had been proved~\cite{Alpoge,Banks}. That case alone would not
suffice here: for $n\ge3$ the fields $\mathbb{Q}(\zeta_n,2^{1/n})$ are not abelian over $\mathbb{Q}$,
so their zeta functions are not products of Dirichlet $L$-functions.

\section{Conclusion and open problems}\label{sec:conclusion}

We have determined exactly when the doubling game reaches a fair distribution. For at least three
fields, the two invariants are the only obstructions, and our algorithms reach the fair distribution
whenever the invariants allow it. For two fields and odd $N$, the answer depends on primitive roots.

The following questions might be interesting for future work.
\begin{itemize}
  \item \emph{Shortest solutions.} Our algorithms do not aim at few moves. How many moves does a good
        pair $(N,k)$ need in the worst case, and is a number of moves polynomial in $k$ and $\log N$
        always enough for $k\geq3$?
  \item \emph{Complexity.} Deciding whether an initial distribution can be made fair is easy by \Ione\
        and \Itwo. How hard is it to find a shortest sequence of moves?
  \item \emph{Two players.} In the two-player version~\cite{LSA,WM}, the player who reaches the equal
        distribution wins. Which player wins from a given initial distribution that can be made fair?
  \item \emph{Other targets.} When an initial distribution $d$ cannot be made fair, what is the smallest
        difference between a maximal and a minimal count in a state reachable from $d$?
\end{itemize}

\paragraph{Use of AI.}
This paper was prepared with the assistance of Claude Opus 5.5 (Anthropic). In particular, it was used to polish the exposition and to generalize the results from an equal to a fair distribution. The authors take full responsibility for the results, proofs and their presentation.

\end{document}